\pdfoutput=1
\documentclass{article}

\usepackage[utf8]{inputenc}
\usepackage[T1]{fontenc}
\usepackage{arxiv}
\usepackage{comment}
\usepackage{url}
\usepackage{microtype}

\usepackage{amsmath}
\usepackage{amssymb}
\usepackage{mathrsfs}
\usepackage{amsthm}
\usepackage{amsfonts}
\usepackage{mathtools}
\usepackage{stmaryrd}
\usepackage{bm}
\usepackage{bbold}
\usepackage{lineno}

\allowdisplaybreaks
\DeclarePairedDelimiter\abs{\lvert}{\rvert}
\DeclarePairedDelimiter\norm{\lVert}{\rVert}

\usepackage{booktabs}
\usepackage{multirow}
\usepackage{nicefrac}
\usepackage{multicol}
\usepackage{diagbox}
\usepackage{array}
\usepackage{enumerate}
\usepackage[normalem]{ulem}

\usepackage{graphicx}
\graphicspath{ {./figs/} }
\usepackage{caption}
\usepackage{subcaption}

\usepackage{tikz}
\usetikzlibrary{shapes.geometric, arrows.meta, positioning}
\usetikzlibrary{arrows.meta,decorations.pathreplacing,calc}

\definecolor{myyellow}{RGB}{235, 175, 0}
\definecolor{myred}{RGB}{230, 30, 30}
\definecolor{mycyan}{RGB}{0, 180, 240}
\definecolor{mypurple}{RGB}{120, 30, 160}
\definecolor{myblue}{RGB}{20, 50, 90}

\usepackage[ruled,vlined]{algorithm2e}
\usepackage[toc,header]{appendix}
\usepackage[tickmarkheight=0.1cm]{todonotes}

\numberwithin{equation}{section}
\newtheorem{theorem}{Theorem}[section]

\newtheorem{lemma}{Lemma}[section]

\newtheoremstyle{iremark}
  {\topsep}{\topsep}{\upshape}{0pt}{\itshape}{.}{5pt plus 1pt minus 1pt}
  {\thmname{#1}\thmnumber{ \itshape#2}\thmnote{ (#3)}}

\theoremstyle{iremark}
\newtheorem{remark}{Remark}

\newenvironment{nalign}{\begin{equation}\begin{aligned}}{\end{aligned}\end{equation}\ignorespacesafterend}

\newcommand{\spc}{{\hspace{0.5cm}}}

\newcommand{\jph}{{j+\frac{1}{2}}}
\newcommand{\half}{\frac{1}{2}}

\newcommand*\dif{\mathop{}\!\mathrm{d}}

\newcommand{\iph}{i+\frac{1}{2}}
\newcommand{\imh}{i-\frac{1}{2}}

\newenvironment{frcseries}{\fontfamily{frc}\selectfont}{}

\newcounter{example}
\renewcommand{\theexample}{\arabic{example}}
\newenvironment{example}[1][]{%
    \refstepcounter{example}%
    \noindent\textbf{Example \theexample.} %
    \ifx&#1&\else\label{#1}\fi
}{\par}

\usepackage{hyperref}
\hypersetup{
    colorlinks=true,
    linkcolor=blue,
    citecolor=magenta,
    urlcolor=red,
    linktoc=all,
    pdfborder={0 0 1}
}

\title{Maximum-principle satisfying semi-discrete Active Flux methods for one-dimensional nonlocal conservation laws}

\author{Nikhil Manoj\\
Institute of Mathematics\\
University of Wuerzburg\\
Wuerzburg, Germany, 97074\\
\texttt{nikhil.manoj@uni-wuerzburg.de} \\\And
Christian Klingenberg\\
Institute of Mathematics\\
University of Wuerzburg\\
Wuerzburg, Germany, 97074\\
\texttt{christian.klingenberg@uni-wuerzburg.de} \\ }

\begin{document}

\maketitle

\begin{abstract}
We propose semi-discrete Active Flux (AF) methods for the numerical approximation of scalar conservation laws with nonlocal flux. The AF method is a third-order generalized finite volume method that evolves point values at cell interfaces in addition to cell averages. To extend the AF framework to nonlocal conservation laws, we discretize the convolution term in the flux and its spatial derivative using suitable quadrature rules that exploit the available degrees of freedom in the AF formulation. Furthermore, we develop limiting procedures for both the cell-average and point value evolutions to ensure that the numerical solution satisfies a discrete global maximum principle (MP). We also extend the proposed framework to higher orders of accuracy and develop suitably adapted MP-preserving limiting strategies. Numerical experiments demonstrate the accuracy and effectiveness of the proposed methods, as well as their ability to preserve the discrete global maximum principle.
\end{abstract}


\section{Introduction}
 We are interested in the numerical approximation of the Cauchy problem for nonlocal conservation laws  \cite{chiarello-globalentropy} of the form:
\begin{nalign}\label{nonlocalequation1d}
\frac{\partial}{\partial t }\rho+ \frac{\partial}{\partial x}\bigl(g(\rho) v(R(t,x))\bigr) &= 0,\quad x\in \mathbb{R},\, t \in (0,T],\\
\rho(0,x) &= \rho_{0}(x), \hspace{0.7cm} x \in \mathbb{R},
\end{nalign}
where $\rho(t,x)$ is the unknown quantity and
$g$ and $v$ are given functions. The convolution is defined as \begin{align}\label{eq: convolution}
R(t,x) = \rho*w_{\eta}(t,x) = \int_{x+a}^{x+b} \rho(t,y)w_{\eta}(y-x) \dif y,
\end{align} where  $w_\eta $ is a given \textit{kernel} function dependent on a parameter $\eta > 0,$ with compact support $[a,b] \subset \mathbb{R}.$ Conservation laws with nonlocal flux were introduced as a tool for incorporating  neighborhood effects in the flow, in the  context of physical models such as traffic flow \cite{ goatin2016, chiarello2018, friedrich2018}, sedimentation \cite{burger2005,burger2016,betancourt2011,chalons2018high}, crowd dynamics \cite{burgergoatin2020,colomboGaravelloMercier2012, ColomboHertyMercier2011, ColomboMercier2012}, supply chains \cite{armbruster2006continuum, ColomboHertyMercier2011} and conveyor belts \cite{Gottlich2014, Rossi2019WellposednessOA}. Well-posedness of the Cauchy problem \eqref{nonlocalequation1d} have been investigated extensively \cite{betancourt2011, amorim2012nonlocal, goatin2016, chiarello2018, burgerconterasvillada2023} for different physical models based on \eqref{nonlocalequation1d}. Other aspects including the multidimensional case \cite{aggarwal2015, manoj2026zamp, beckers2026}, the nonlocal to local asymptotic limit \cite{colombocrippa2019, bressanshen2020,  huangdu2023} and  generalized models \cite{chiarello2020, chiarello2021,   friedrichgottlich22, friedrichgöttlichrossi_2021, chiarellotosin2023} have also been of wide interest. Simultaneous to these theoretical and modeling advancements, numerical methods for these models have also progressed. First-order numerical methods for nonlocal problems were studied in \cite{betancourt2011, goatin2016, chiarello-globalentropy, friedrich2018, chiarello2019multiclass, friedrich2023}, where the numerical methods were additionally employed as a tool to establish the well-posedness of the underlying Cauchy problem \eqref{nonlocalequation1d}.  Further, second-order methods  for the one-dimensional and multidimensional systems were studied in \cite{gowda2023, manoj2026c,sudha2026ima}
 and \cite{manoj2026zamp}, respectively. High-order DG and WENO methods for \eqref{nonlocalequation1d} were developed in \cite{chalons2018}. In \cite{friedrich2019CWENO}, the authors developed high-order CWENO methods which satisfied a global maximum principle for traffic flow models of the form \eqref{nonlocalequation1d}.
 \par
This article aims to devise and  investigate  Active Flux-type methods for the numerical approximation of \eqref{nonlocalequation1d}. The Active Flux method is a generalized finite volume method proposed in \cite{EymannRoe2011ActiveFlux} based on an idea originally from \cite{vanleer1977}. The defining feature of Active Flux method is the simultaneous evolution of point values at the cell interfaces as additional degrees of freedom, along with cell-averages. This leads to a globally continuous reconstruction of the unknown, resulting in a third-order finite-volume type method which doesn't require exact/approximate Riemann solvers. The cell-average is evolved using a conservative finite-volume type formulation, whereas the point value degrees of freedom are evolved in a non-conservative fashion. The Active Flux method has been applied successfully to a wide range of hyperbolic equations \cite{barsukow_2021_jsc, abgrall_barsukow2023, duan2025, duan_2025_MHD, barsukow_berberich24} and its various properties including bound-preservation \cite{duan2025, duan_2025_MHD, abgrall2025pampaSWE}, well-balancing \cite{barsukow_berberich24, abgrall2025pampaSWE}, stationarity preservation \cite{Barsukow2025Fourier} have been investigated. Two major philosophies have emerged in the design of the Active Flux method. The first one is a \lq fully-discrete\rq \,  version \cite{EymannRoe2011ActiveFlux, EymannRoe2011ActiveFluxSystems, EymannRoe2013MultidimensionalActiveFlux}, which requires,  for the evolution in time,  the knowledge of suitable exact/approximate evolution operators corresponding to the PDE. Another approach is the \lq semi-discrete\rq \,  one  \cite{abgrall_barsukow2023, barsukow_lisa26, Barsukow2025Stationarity}, which relies on designing appropriate semi-discrete formulas for the cell-averages and point values and then uses a method-of-lines approach \cite{gottlieb1998otalVD} for time-stepping. In this work, we  follow the latter approach.   
\par
\par
A crucial aspect in the numerical approximation of \eqref{nonlocalequation1d} is the accurate discretization of the nonlocal
convolution term \eqref{eq: convolution} in the flux function, see \cite{gowda2023, friedrich2019CWENO, chalons2018high}. To propose an Active Flux method for \eqref{nonlocalequation1d}, the convolution term \eqref{eq: convolution} poses further challenges since the
non-conservative update formula for point values requires an approximation of the spatial derivative of the flux function. For the nonlocal flux function in \eqref{nonlocalequation1d}, this necessitates the approximation of the spatial derivative of the convolution term, in addition to an approximation of the convolution. By designing suitable discretizations of these terms, we propose a semi-discrete Active Flux method.  The semi-discrete method is then integrated in time using a Strong Stability Preserving Runge-Kutta (SSPRK) third-order method \cite{gottliebsigalshu2001} to obtain a fully-discrete method.


An important property of entropy-weak solutions of \eqref{nonlocalequation1d} in the context of traffic flow
(see \cite{chiarello2018, friedrich2018}) is that they satisfy a global maximum principle. As any high-order method, in its original form the Active Flux
method may not preserve this property in general- near discontinuities it may produce overshoots/ undershoots, leading to densities outside the physical range and, through the convolution, to
non-physical velocities. We therefore devise a limiting procedure based on convex blending with
maximum principle preserving low-order updates, and prove that the resulting method satisfies a discrete
global maximum principle (MP). The main contributions of this article are:
\begin{itemize}
\item Active Flux-type methods are proposed for the approximation of nonlocal conservation laws, using suitable discretizations of the convolution term and  its derivative. The degrees of freedom available in the Active Flux formulation are exploited to approximate these terms.
    \item To ensure that the proposed methods satisfy a  discrete maximum principle, we blend the high-order Active Flux residuals with maximum principle
  preserving low-order residuals. For the conservative cell-average update, we choose the low-order method to be the
  Godunov-type finite-volume method of \cite{friedrich2018} and the blending follows a similar approach as in \cite{duan2025}. For the non-conservative point value update,
  we devise a novel low-order Active-Flux method 
  and prove that it satisfies the maximum principle. The low-order and high-order point value updates are then appropriately blended to yield an MP-satisfying method.
    \item Extension of the proposed Active Flux method to orders of accuracy higher than three is studied. In particular, a fifth-order method is developed by introducing additional point values inside the computational cells as additional degrees of freedom (DOF). For MP satisfaction, the evolution of the additional point value degrees of freedom is  limited by a suitable adaptation of the interface point value limiting developed for third-order AF.
    \item Numerical experiments are conducted to validate the order of  accuracy and the MP-satisfying property of the proposed AF methods.
\end{itemize}
\par
The rest of article is organized as follows. In Section \ref{ref:prelim}, we describe  two physical models of interest which are based on the nonlocal conservation law \eqref{nonlocalequation1d} and certain preliminaries. Section \ref{sec:af} details the design of a third-order semi-discrete Active Flux method with suitable discretizations of the convolution terms. In Section \ref{sec:maxpri}, we develop maximum principle satisfying limiting strategies for the third-order AF method. The extension of the AF method and the corresponding limiting strategy to higher-orders of accuracy is discussed in Section \ref{sec:af5}. Finally, in Section \ref{sec:numerics}, numerical experiments implemented with the proposed AF methods are presented.

\section{Preliminaries}\label{ref:prelim}
We denote $\mathbb{R}^{+} \coloneqq [0, +\infty)$ and the $L^\infty-\mbox{norm}$  is denoted by $\norm{\cdot}.$ Here, we primarily focus on the Cauchy problem \eqref{nonlocalequation1d} in two settings:
\subsection{Nonlocal traffic flow}\label{sec:traffic}
 Denote $I := [0, \rho_{\mathrm{max}}] \subseteq \mathbb{R}^{+}, \rho_{\max} >0.$ For nonlocal traffic-flow, following \cite{goatin2016, chiarello2018, friedrich2018}, we assume in \eqref{nonlocalequation1d} that $v \in  \mathrm{C}^{2}(I; \mathbb{R}^{+}) $ with $ \ v^\prime \leq 0, g \in \mathrm{C}^{1}(I; \mathbb{R}^{+}) $ with $ \  g^\prime \geq 0$ and for a fixed $\eta > 0,$ we consider  $w_{\eta} \in \mathrm{C}^{1}([0, \eta]; \mathbb{R}^{+}) $ {with}  $\ w_{\eta}^\prime \leq 0, \int_{0}^{\eta} w_{\eta}(x) \dif x = 1,$
where the convolution term \eqref{eq: convolution} in \eqref{nonlocalequation1d} is defined as 
\begin{align}\label{eq: conv_traffic}
R(t, x) = \int_{x}^{x+\eta} \rho(t,y)w_{\eta}(y-x) \dif y.
\end{align} Note that the convolution \eqref{eq: conv_traffic} happens in the forward interval $[x, x+\eta],$ indicating the evaluation by drivers of the mean density in a finite neighborhood ahead of them.

\subsection{Nonlocal sedimentation}\label{sec:sed}
For nonlocal sedimentation, following \cite{friedrich2019CWENO, chalons2018high}, we consider \eqref{nonlocalequation1d} with the functions $v$ and $g$ given by
\begin{align}\label{hyp:sed}
    g(\rho) = \rho(1-\rho)^{\alpha}, \, v(R) = (1-R)^{\beta},\, R(t, x) = \int_{x-2\eta}^{x+2\eta} \rho(t,y)w_{\eta}(y-x) \dif y,
\end{align} where $\alpha =0$ or $\alpha \geq 1,$ $\beta \geq 1$ and $w_\eta: [-2\eta, 2\eta] \rightarrow \mathbb{R}^+$ is a symmetric and piecewise smooth kernel
function which satisfies  $\int_{-2\eta}^{2\eta} w_{\eta}(x) \dif x = 1.$

\section{Semi-discrete Active Flux method}\label{sec:af} 
In this section, we propose a third-order semi-discrete Active Flux method \cite{abgrall_barsukow2023, duan2025, barsukow_lisa_2026} to approximate \eqref{nonlocalequation1d}.
We consider a mesh of size $\Delta x$ to partition  the spatial domain $\mathbb{R}$ into uniform cells of the form $C_{i} = [x_{\imh}, x_{\iph})$ with cell-centers $x_{i} = (x_{\imh}+x_{\iph})/2$ such that $x_{\iph} - x_{\imh} = \Delta x$ and  $ \mathbb{R} = \bigcup_{i \in \mathbb{Z}} C_i.$ The temporal domain $[0,T] \subset \mathbb{R}^{+}$ is discretized using a time-step $\Delta t$ and we set $\lambda := \Delta t/ \Delta x$ to be a constant.  In the third-order semi-discrete Active Flux method \cite{abgrall_barsukow2023, barsukow_lisa_2026}, at any given time $t$, we consider two kinds of  degrees of freedom (DOF) (i) cell-averages $\bar{\rho}_{i}(t)$ and (ii) interface point values $\rho_{\iph}(t), \, i \in \mathbb{Z}.$\\
\subsection{Active flux reconstruction} \label{sec:af_recon} Given the global degrees of freedom $\{\rho_{i +\half}(t), \, \bar{\rho}_{i}(t)\}_{i \in \mathbb{Z}},$ inside each cell $C_i, \, i \in \mathbb{Z},$ we consider the unique parabolic function $\tilde{\rho}_{i}$ satisfying 
\begin{align}
   & \tilde{\rho}_{i}(x_{i \pm \half}) := \rho_{i \pm \half}(t),  \quad \quad \frac{1}{\Delta x}\int_{x_{\imh}}^{x_{\iph}}\tilde{\rho}_{i}(x)\dif x = \bar{\rho}_{i}(t), \label{eq:afrecon}
\end{align} which takes the explicit form
\begin{align}\label{eq:afrecon_formula}
     \tilde{\rho}_{i}(x-x_i) &= 3\left(\rho_{\iph}(t) + \rho_{\imh}(t) - 2\bar{\rho}_i(t) \right) \frac{(x - x_i)^2}{\Delta x^2} + \left( \rho_{\iph}(t) - \rho_{\imh}(t) \right) \frac{(x-x_i)}{\Delta x} \\ & \spc + \frac{1}{4}\left(6 \bar{\rho}_{i}(t) - \rho_{\imh}(t) - \rho_{\iph}(t) \right). \nonumber
\end{align}
This leads to a globally continuous reconstruction of the numerical solution given by
\begin{align}
    \tilde{\rho}(x) = \tilde{\rho}_{i}(x), \quad \mbox{for} \, x \in [x_{\imh}, x_{\iph}). \label{eq:afrecon_global}
\end{align}We note that the global reconstruction \eqref{eq:afrecon_global} need not be differentiable at the cell interfaces $\{x_{\iph}\}_{i \in \mathbb{Z}}.$ This property of the reconstruction can be exploited for  inducing upwinding in the evolution formula for interface point values, as elaborated in Section \ref{subsec:pointevol}.

\subsection{Cell-average evolution}\label{sec:caevolaf3}
 Integrating the conservation law \eqref{nonlocalequation1d} over  the cell $C_{i}= [x_{\imh}, x_{\iph}),$ $i \in \mathbb{Z}$ yields the following semi-discrete formula 
\begin{align}\label{eq:af_ca}
    \frac{d}{dt} \bar{\rho}_{i}(t) & = - \frac{1}{\Delta x} \left( g(\rho_{\iph})v(R_{\iph}) -  g(\rho_{\imh})v(R_{\imh}) \right),
\end{align}
where $\displaystyle \bar{\rho}_{i}(t):=\frac{1}{\Delta x} \int_{\imh}^{\iph} \rho(t, x) \dif x$ is the cell-average  and  \begin{align}\label{eq:conv_scheme}
    R_{\iph} \approx \int_{x_{\iph}+a}^{x_{\iph}+b} \rho(t,y)w_{\eta}(y-x_{\iph}) \dif y,
\end{align} is a sufficiently accurate approximation of the convolution term \eqref{eq: convolution} evaluated at $x= x_{\iph},$ the choice of which will be elaborated in Section \ref{subsec:conv}. Unlike standard finite-volume methods for nonlocal conservation laws (see \cite{friedrich2018, friedrich2019CWENO, chiarello2018}), the cell-average update \eqref{eq:af_ca} uses the nonlocal flux evaluated at the interface point values and does not require an approximate Riemann solver.

\subsection{Point value evolution}\label{subsec:pointevol}
A pointwise evaluation of the nonlocal conservation law  \eqref{nonlocalequation1d} at $x=x_{\iph}$ yields \begin{align}\label{eq:ptevol_a}
    \frac{\partial}{\partial {t}}\rho(t, x_{\iph}) = -\frac{\partial}{\partial {x}}\bigl(g(\rho(t, x_{\iph})) v(\rho*w_{\eta})(t, x_{\iph})\bigr).\end{align}
From \eqref{eq:ptevol_a}, a semi-discrete evolution formula for the point values can be written as follows
\begin{align}\label{eq:af_ptupdate}
    \frac{d}{dt} {\rho}_{\iph}(t) & = -\left( g^{\prime}(\rho_{\iph})v(R_{\iph}) \left(\frac{\partial}{\partial x}\tilde{\rho}\right)_{\iph} +  g(\rho_{\iph})v^{\prime}(R_{\iph}) \left({\partial_x}R\right)_{\iph} \right),
\end{align} where $R_{\iph}$ is as in \eqref{eq:conv_scheme} and $\left({\partial_x}R\right)_{\iph}$ is an approximation of the spatial derivative of the convolution term evaluated at $x = x_{\iph}$.
The point value evolution in semi-discrete Active Flux method \cite{abgrall_barsukow2023, barsukow_lisa26, duan2025} generally incorporates upwinding, achieved by exploiting the non-differentiability of the Active Flux reconstruction \eqref{eq:afrecon_global} at the interfaces.  This principle boils down to evaluating the sign of the coefficient $ g^{\prime}(\rho_{\iph})v(R_{\iph})$ in \eqref{eq:af_ptupdate}, and splitting \eqref{eq:af_ptupdate} in the form
\begin{align}\label{eq:af_ptupdate_b}
    \frac{d}{dt} {\rho}_{\iph}(t) & = -\left( \left(g^{\prime}(\rho_{\iph})v(R_{\iph})\right)_{+} \left(\frac{\partial}{\partial x}\tilde{\rho}\right)_{\iph}^{+}+ \left(g^{\prime}(\rho_{\iph})v(R_{\iph})\right)_{-} \left(\frac{\partial}{\partial x}\tilde{\rho}\right)_{\iph}^{-}  \right.\\ & \left. \spc \spc +  g(\rho_{\iph})v^{\prime}(R_{\iph}) (\partial_x R)_{\iph} \right), \nonumber
\end{align} where 
\begin{align}\label{eq:recon_der}
    \left(\frac{\partial}{\partial x}\tilde{\rho}\right)_{\iph}^{+} := \lim_{x \rightarrow x_{\iph}^{-}} \frac{d}{d x}\tilde{\rho}_{i}(x), \quad \left(\frac{\partial}{\partial x}\tilde{\rho}\right)_{\iph}^{-} := \lim_{x \rightarrow x_{\iph}^{+}} \frac{d}{d x}\tilde{\rho}_{i+1}(x).
\end{align}
In particular, for the traffic-flow model described in Section \ref{sec:traffic}, since $g^{\prime}(\rho_{\iph})v(R_{\iph}) \geq 0,$ $\forall i \in \mathbb{Z},$  the point value update formula \eqref{eq:af_ptupdate_b} reduces to 
\begin{align}\label{eq:af_pt}
\frac{d}{dt} {\rho}_{\iph}(t) & = -\left( g^{\prime}(\rho_{\iph})v(R_{\iph}) \left(\frac{\partial}{\partial x}\tilde{\rho}\right)_{\iph}^{+}+  g(\rho_{\iph})v^{\prime}(R_{\iph}) (\partial_x R)_{\iph} \right).
\end{align}
The formulas \eqref{eq:af_ca},\eqref{eq:af_ptupdate_b} together constitute the semi-discrete Active Flux method for \eqref{nonlocalequation1d}. In particular, for the nonlocal traffic flow model
(see Section \ref{sec:traffic}), the method reduces to \eqref{eq:af_ca},\eqref{eq:af_pt}.

\subsection{Discretization of the convolution term}\label{subsec:conv}
To discretize the convolution term \eqref{eq: convolution}, we make use of the Active Flux reconstruction \eqref{eq:afrecon_global}. In each cell $C_i,\, i \in \mathbb{Z},$ the cell-center value of $\tilde{\rho}_{i}$ in \eqref{eq:afrecon} can be obtained from  the Active Flux reconstruction \eqref{eq:afrecon} as\begin{align} \label{eq:cc_values}
     \rho_{i}^{c} := \frac{3}{2}\bar{\rho}_{i} - \frac{1}{4} \left(\rho_{\imh} + \rho_{\iph} \right).
\end{align}
We note that \eqref{eq:cc_values} can be equivalently understood as the Simpson's quadrature formula, which is exact for the  polynomial $\tilde{\rho}_i$ of degree two in \eqref{eq:afrecon_formula}.  Now,  with the interface values $\{\rho_{\iph}\}_{i \in \mathbb{Z}}$ and the cell-center values $\{\rho_{i}^c\}_{i \in \mathbb{Z}}$ at hand, we use the composite Simpson's quadrature rule to approximate the convolution term \eqref{eq:conv_scheme}, with third-order accuracy. Below, we describe this for the two cases of interest.
\subsubsection{Traffic flow}
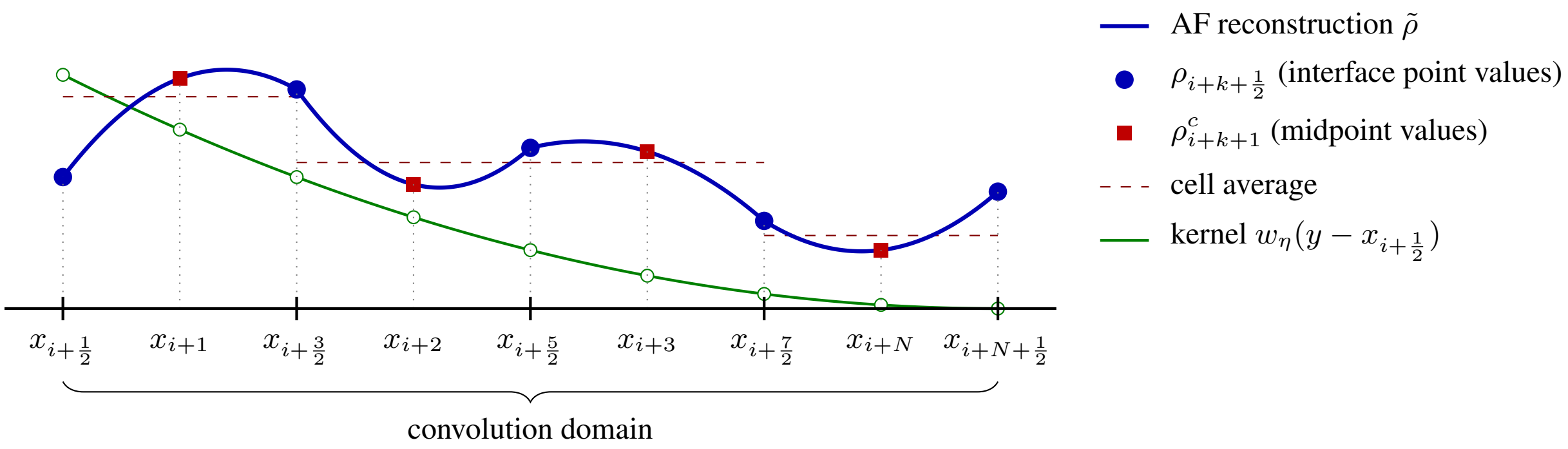
\begin{figure}[t]
\centering
\begin{tikzpicture}[
    >=Stealth,
    every node/.style={font=\small},
    iface/.style={circle,fill=blue!70!black,inner sep=1.9pt},    
    mid/.style={rectangle,fill=red!75!black,inner sep=2.1pt},    
    kpt/.style={circle,draw=green!50!black,fill=white,inner sep=1.3pt}, 
]

\def\dx{2.4}          
\def\N{4}             
\def\vs{1.5}          
\def\ws{2.4}          
\pgfmathsetmacro{\L}{\N*\dx}

\draw[green!50!black,thick,domain=0:\L,samples=60,smooth]
    plot (\x,{\ws*(1-\x/\L)^2});
\foreach \k in {0,...,\N}{
    \pgfmathsetmacro{\xx}{\k*\dx}
    \node[kpt] at (\xx,{\ws*(1-\xx/\L)^2}) {};
}
\foreach \k in {0,...,\numexpr\N-1\relax}{
    \pgfmathsetmacro{\xx}{(\k+0.5)*\dx}
    \node[kpt] at (\xx,{\ws*(1-\xx/\L)^2}) {};
}

\foreach \k/\rl/\rr/\ua in {0/0.9/1.5/1.45,
                            1/1.5/1.1/1.0,
                            2/1.1/0.6/1.0,
                            3/0.6/0.8/0.5}{
    \pgfmathsetmacro{\xl}{\k*\dx}
    \pgfmathsetmacro{\rc}{(6*\ua-\rl-\rr)/4}
    \draw[red!50!black,dashed,thin] (\xl,{\vs*\ua}) -- (\xl+\dx,{\vs*\ua});
    \draw[very thick,blue!70!black,domain=0:1,samples=50,smooth]
        plot ({\xl+\x*\dx},
              {\vs*(\rl*2*(\x-0.5)*(\x-1)+\rc*4*\x*(1-\x)+\rr*2*\x*(\x-0.5))});
    \node[mid] at (\xl+0.5*\dx,{\vs*\rc}) {};
    \draw[dotted,gray] (\xl+0.5*\dx,0) -- (\xl+0.5*\dx,{\vs*\rc});
    \node[iface] at (\xl,{\vs*\rl}) {};
    \draw[dotted,gray] (\xl,0) -- (\xl,{\vs*\rl});
}
\node[iface] at (\L,{\vs*0.8}) {};
\draw[dotted,gray] (\L,0) -- (\L,{\vs*0.8});

\draw[thick] (-0.6,0) -- (\L+0.6,0);
\foreach \k/\lab in {0/{x_{i+\frac12}},1/{x_{i+\frac32}},2/{x_{i+\frac52}},
                     3/{x_{i+\frac72}},4/{x_{i+N+\frac12}}}{
    \draw[thick] (\k*\dx,-0.12) -- (\k*\dx,0.12);
    \node[below=4pt] at (\k*\dx,0) {$\lab$};
}
\foreach \k/\lab in {0/{x_{i+1}},1/{x_{i+2}},2/{x_{i+3}},3/{x_{i+N}}}{
    \node[below=4pt] at ({(\k+0.5)*\dx},0) {$\lab$};
}

\draw[decorate,decoration={brace,mirror,amplitude=6pt}]
    (0,-0.75) -- (\L,-0.75) node[midway,below=7pt]
    {convolution domain};

\begin{scope}[shift={(\L+1.4,2.9)}]
  \draw[very thick,blue!70!black] (-0.35,0) -- (0.15,0);
  \node[anchor=west] at (0.25,0) {AF reconstruction $\tilde{\rho}$};
  \node[iface] at (-0.1,-0.55) {};
  \node[anchor=west] at (0.25,-0.55) {$\rho_{i+k+\frac12}$ (interface point values)};
  \node[mid] at (-0.1,-1.1) {};
  \node[anchor=west] at (0.25,-1.1) {$\rho^{c}_{i+k+1}$ (midpoint values)};
  \draw[red!50!black,dashed] (-0.35,-1.65) -- (0.15,-1.65);
  \node[anchor=west] at (0.25,-1.65) {cell average};
  \draw[green!50!black,thick] (-0.35,-2.2) -- (0.15,-2.2);
  \node[anchor=west] at (0.25,-2.2) {kernel $w_\eta(y-x_{i+\frac12})$};
\end{scope}

\end{tikzpicture}
\caption{A representation of the 
stencil $[x_{i+\frac12},x_{i+\frac12}+\eta]$ with $\eta = 4\Delta x$ used for computing the convolution term $R_{i+\frac12}$  \eqref{eq:conv_simpsons_a}. Point values $\rho_{i+k+\frac12}$ (dots) and midpoint
values $\rho^c_{i+k+1}$ (squares) are the quadrature nodes, and the kernel $w_\eta$ (green)
is sampled at the same nodes to obtain the weights $w_\eta^{k}$ and $w_\eta^{k+\frac12}$.}
\label{fig:conv_stencil}
\end{figure}

For the traffic-flow model described in Section \ref{sec:traffic}, we consider the approximation 
\begin{align}\label{eq:conv_simpsons}
   \sum_{k=0}^{N-1}\int_{x_{\iph}+ k\Delta x}^{x_{\iph}+(k+1)\Delta x} \rho(t,y)w_{\eta}(y-x_{\iph}) \dif y&\approx  R_{\iph}, 
\end{align}
where $N := {\eta/\Delta x} \in \mathbb{N},$ and   \begin{align}\label{eq:conv_simpsons_a}\displaystyle R_{\iph}  := \frac{\Delta x}{6}\sum_{k=0}^{N-1} \left( \rho_{i+k+\half}w_{\eta}^k +4 \rho_{i+k+1}^c w_{\eta}^{k+\half} + \rho_{i+k+\frac{3}{2}}w_{\eta}^{k+1}  \right),
\end{align} and the quadrature weights are given by \begin{nalign}\label{eq:weights}
    w_\eta^{k} &:= w_\eta(k \Delta x), \quad \mbox{for} \, k \in \{0, 1, \dots, N\},\\ \quad w_\eta^{k+\half} &:= w_\eta\left((k+ \half) \Delta x\right), \quad \mbox{for} \, k \in \{0, 1, \dots, N-1\}
\end{nalign}  A representation of the stencil corresponding to the convolution approximation \eqref{eq:conv_simpsons_a} is given in Figure \ref{fig:conv_stencil}.

\subsubsection{Sedimentation}
For the sedimentation model described in Section \ref{sec:sed}, we approximate the convolution term \eqref{eq: convolution} as follows
\begin{nalign}\label{eq:conv_simpsons_sed}
   R_{\iph} &= \sum_{k=-N}^{N-1}\int_{x_{\iph}+ k\Delta x}^{x_{\iph}+(k+1)\Delta x} \rho(t,y)w_{\eta}(y-x_{\iph}) \dif y \\& = \frac{\Delta x}{6}\sum_{k=-N}^{N-1} \left( \rho_{i+k+\half}w_{\eta}^k +4 \rho_{i+k+1}^{c}w_{\eta}^{k+\half} + \rho_{i+k+\frac{3}{2}}w_{\eta}^{k+1}  \right),
\end{nalign} where $N:= {2\eta/ \Delta x} \in \mathbb{N},$ and
\begin{align*}
    w_\eta^{k} &:= w_\eta(k \Delta x), \quad \mbox{for} \, k \in  \{-N, -N+1, \dots, N\}\\ 
    w_\eta^{k+\half}&:= w_\eta\left((k+\half) \Delta x\right), \quad \mbox{for} \, k \in  \{-N, -N+1, \dots, N-1\}.
\end{align*}
 
\begin{remark}\label{eq:zhangshu}
In the Active Flux reconstruction \eqref{eq:afrecon_formula}, even when the cell-average and point value DOFs  lie in a given interval $[\rho_{\min}, \rho_{\max}] \subset \mathbb{R}^+,$ the cell-center values computed in \eqref{eq:cc_values} need not. In other words, it is not true in general that $\rho_{i}^c(t) \in [\rho_{\min}, \rho_{\max}]$ for all $i \in \mathbb{Z}.$ This may  result in a convolution approximation $R_{\iph}$ which does not satisfy $R_\jph \in [0, \rho_{\max}],$ and therefore, is not in the argument of the velocity function $v,$ as per the hypotheses in Section \ref{sec:traffic}. To address this, for each cell $C_i$ in which $\rho_{i}^c(t) \notin [\rho_{\min}, \rho_{\max}],$  we use the linear scaling-limiter of \cite{zhangshu2010} on the reconstruction \eqref{eq:afrecon} as follows
\begin{align}
     \hat{\rho}_{i}(x) := \bar{\rho}_{i} + \theta_{i}\left( \tilde{\rho}_{i}(x-x_i) - \bar{\rho}_{i} \right),
\end{align} where \begin{align}
    \theta_{i} &:= \min \left\{ \frac{\abs{\rho_{\max} - \bar{\rho}_{i}}}{\abs{M_i - \bar{\rho}_{i}}}, \frac{\abs{\rho_{\min} - \bar{\rho}_{i}}}{\abs{m_i - \bar{\rho}_{i}}}, 1  \right\}, \quad  m_i := \min\{\rho_{\imh}, \rho_{i}^c, \rho_{\iph}\}, \quad  M_i := \max\{\rho_{\imh}, \rho_{i}^c, \rho_{\iph}\}.
\end{align} In cells where $\rho^c_{i+k+1} \notin [\rho_{\min}, \rho_{\max}],$ we replace the terms $\rho_{i+k+\half},  \rho_{i+k+1}^c \, \mbox{and} \, \rho_{i+k+\frac{3}{2}}$ in the convolution formula \eqref{eq:conv_simpsons_a}      by $\hat{\rho}_{i}(x_{i+k+\half}),  \hat{\rho}_{i}(x_{i+k+1}) \, \mbox{and} \, \hat{\rho}_{i}(x_{i+k+\frac{3}{2}}).$ This will ensure that $R_{\iph} \in [0, \rho_{\max}],$ $\forall i \in \mathbb{Z}.$

\end{remark}

\begin{remark}(Normalization of the convolution weights)\label{rem:conv_normal} To ensure that convolution approximation \eqref{eq:conv_simpsons} lies in the domain $[0, \rho_{\max}]$ in which the velocity function $v$ is defined, we need to ensure that the weights $w_\eta^{k} ,w_\eta^{k+\half}$ defined in \eqref{eq:weights} satisfy 
\begin{align}\label{eq:normalize_conv_a}
  \frac{\Delta x}{6}\sum_{k=0}^{N-1} \left( w_{\eta}^k +4 w_{\eta}^{k+\half} + w_{\eta}^{k+1}  \right) = 1.
\end{align} Since the Simpson's quadrature rule is exact for polynomials up to degree 3, \eqref{eq:normalize_conv_a} holds true for polynomial kernel functions with degree up to 3. For other kernel functions, in \eqref{eq:conv_simpsons} we instead use the following weights
\begin{align}
    \hat{w}_\eta^{k} := \frac{1}{C_{\Delta x}}w_\eta(k \Delta x), \quad \hat{w}_\eta^{k+\half} := \frac{1}{C_{\Delta x}}w_\eta\left((k+ \half) \Delta x \right),
\end{align} where $\displaystyle C_{\Delta x}:=  \frac{\Delta x}{6}\sum_{k=0}^{N-1} \left( w_{\eta}^k +4 w_{\eta}^{k+\half} + w_{\eta}^{k+1}  \right).$  
\end{remark}

\subsubsection{Spatial derivative  of the  convolution term}
The point value update  \eqref{eq:af_ptupdate_b} requires an approximation of the spatial derivative of the convolution term \eqref{eq: convolution}. Applying Leibniz integral rule to \eqref{eq: convolution}, we write
\begin{align}\label{conv_der_leibniz}
    \partial_x R(t,x) = \rho(t, x+b) w_{\eta}(b)  -  \rho(t, x+a) w_{\eta}(a) - \int_{x+a}^{x+b}\rho(t, y) w_\eta^{\prime}(y-x) \dif y.  
\end{align}
For the convolution \eqref{eq: conv_traffic} corresponding to the traffic-flow model, we can discretize \eqref{conv_der_leibniz} using Simpson's quadrature rule as
\begin{align}\label{eq:convx_3rd}
    (\partial_x R)_{\iph} &:= w_\eta^{N}\,\rho_{i+N+\frac12}-w_\eta^{0}\,\rho_{i+\frac12}
    -\frac{\Delta x}{6}\sum_{k=0}^{N-1} \left( \rho_{i+k+\half}w^\prime_{\eta,k} +4 \rho_{i+k+1}^c w^\prime_{\eta,k+\half} + \rho_{i+k+\frac{3}{2}}w^\prime_{\eta,k+1}  \right),
\end{align} where \begin{nalign}\label{eq:weights_der}
    w^\prime_{\eta,k} &:= w^\prime_\eta(k \Delta x), \quad \mbox{for} \, k \in \{0, 1, \dots, N\},\\
    w^\prime_{\eta,k+\half} &:= w^\prime_\eta\left((k+ \half) \Delta x\right), \quad \mbox{for} \, k \in \{0, 1, \dots, N-1\}.
\end{nalign}
Similarly, the derivative of the convolution \eqref{hyp:sed} corresponding to the sedimentation model can be discretized as
\begin{align*}
    (\partial_x R)_{\iph} &:= w_\eta^{N}\,\rho_{i+N+\frac12}-w_\eta^{-N}\,\rho_{i+\frac12-N}
   \\ & \spc -\frac{\Delta x}{6}\sum_{k=-N}^{N-1} \left( \rho_{i+k+\half}w^\prime_{\eta,k} +4 \rho_{i+k+1}^c w^\prime_{\eta,k+\half} + \rho_{i+k+\frac{3}{2}}w^\prime_{\eta,k+1}  \right),
\end{align*} where \begin{align*}
    w^\prime_{\eta,k} &:= w^\prime_\eta(k \Delta x), \quad \mbox{for} \, k \in \{-N, -N+1, \dots, N\},\\
    w^\prime_{\eta,k+\half} &:= w^\prime_\eta\left((k+ \half) \Delta x\right), \quad \mbox{for} \, k \in \{-N, -N+1, \dots, N-1\}.
\end{align*}



\subsection{Time integration} 

 To obtain a fully-discrete method, we integrate the semi-discrete formulas \eqref{eq:af_ca},\eqref{eq:af_pt} in time using a third-order Strong Stability Preserving Runge Kutta (SSPRK-3)  method \cite{gottlieb1998otalVD, gottliebsigalshu2001} given by
\begin{align}\label{eq:ssprk3}
    \rho^{*} &= \rho^{n} + \Delta t L(\rho^n), \nonumber \\
     \rho^{**} &= \frac{3}{4}\rho^{n} + \frac{1}{4}\left(\rho^{*} + \Delta t L(\rho^*) \right), \\
     \rho^{n+1} &= \frac{1}{3}\rho^{n} + \frac{2}{3}\left(\rho^{**} + \Delta t L(\rho^{**}) \right), \nonumber
\end{align}
where $L$ denotes the right-hand side of the 
semi-discrete formulas \eqref{eq:af_ca},\eqref{eq:af_ptupdate_b}. The time-stepping \eqref{eq:ssprk3} is formally third-order accurate \cite{gottlieb1998otalVD}. It is straightforward to see that the SSPRK-3 time stepping  \eqref{eq:ssprk3} can be written as a convex combination of first-order Euler-forward steps, given  by
\begin{align}\label{eq:euler}
     \rho^{n+1} &= \rho^{n} + \Delta t L(\rho^n). 
\end{align}

\section{Maximum principle}\label{sec:maxpri}
The entropy-weak solution $\rho$ to the Cauchy problem \eqref{nonlocalequation1d} considered in Section \ref{sec:traffic} (traffic flow) satisfies a global maximum principle (see \cite{chiarello2018, friedrich2018})  
\begin{align}\label{eq:maxpri_analy}
  \inf_{x \in \mathbb{R}} {\rho}_{0}(x) \leq {\rho}(t,x) \leq \sup_{x \in \mathbb{R}} {\rho}_{0}(x), \quad \mbox{for}\, a.e. \,\, t > 0,\, x \in \mathbb{R},
\end{align} under the hypotheses considered in Section \ref{sec:traffic} on the functions $g, v$ and $w_\eta.$
However, as with other high-order methods (see for example \cite{friedrich2019CWENO}), the Active Flux method \eqref{eq:af_ca}, \eqref{eq:af_pt} combined with the SSPRK-3 time-integration \eqref{eq:ssprk3} need not necessarily satisfy a discrete counterpart of \eqref{eq:maxpri_analy}. To ensure that the numerical solutions preserve the global maximum principle, we devise a  limiting procedure for the cell-average \eqref{eq:af_ca} and point value \eqref{eq:af_pt} update formulas.  The core idea is to blend the high-order residuals on the right-hand side of \eqref{eq:af_ca},\eqref{eq:af_pt}, with suitable MP-satisfying low-order residuals.  Our approach for limiting the cell-averages is in principle similar to the limiting proposed for Active Flux in \cite{duan2025}. For the point value evolution, we propose a novel limiting strategy which is based on a new low-order point value update formula,  which is carefully designed to be provably MP-satisfying.

\subsection{Limiting for cell-average evolution}
\subsubsection{MP-satisfying low-order update}
First, we consider a first-order Godunov-type  \cite{friedrich2018} semi-discrete finite-volume formula for the cell-averages, given by
\begin{align}\label{eq:loavg_sd}
    \frac{d}{dt} \bar{\rho}_{i} & = - \frac{1}{\Delta x} \left( g(\bar{\rho}_{i})v(R_{\iph}^{LO}) -  g(\bar{\rho}_{i-1})v(R_{\imh}^{LO}) \right),
\end{align}  where \begin{align}\label{eq:lo_conv}
    R_{\iph}^{LO} := \Delta x \sum_{k=0}^{N-1} w_\eta^k\bar{\rho}_{i+k+1} ,
\end{align}
is a low-order approximation of the convolution term given in \eqref{eq: conv_traffic}, with the weights $w_\eta^k$ as defined in \eqref{eq:weights}. Upon integrating the semi-discrete low-order method \eqref{eq:loavg_sd} in time using an Euler forward time-step \eqref{eq:euler}, we obtain
\begin{align}\label{eq:lo_euler_avg}
   \bar{\rho_i}^{n+1, LO}= \bar{\rho_i}^{n} - \lambda \left( g(\bar{\rho}_{i})v(R_{\iph}^{LO}) -  g(\bar{\rho}_{i-1})v(R_{\imh}^{LO}) \right).
\end{align} Using calculations similar to those in \cite{friedrich2018}, we can show that the low-order method  \eqref{eq:lo_euler_avg} preserves the maximum principle.
\begin{lemma}
    Let $\bar{\rho}_{i}^{n} \in [\rho_{\min}, \rho_{\max}] \subseteq [0, \rho_{\mathrm{max}}]$ for all $i \in \mathbb{Z}.$ Then, under the CFL (Courant-Friedrichs-Lewy) condition \ \begin{align}\label{eq:cfl}
        \frac{\Delta t }{\Delta x} \leq \frac{1}{\norm{g^\prime} \norm{v} + \Delta x w_{\eta}^0 \norm{g} \norm{v^\prime}},
    \end{align} the  first-order Euler forward method \eqref{eq:lo_euler_avg} satisfies   $${\rho}_{\min} \leq \bar{\rho}_{i}^{n+1, L0} \leq \rho_{\max},$$ for all $i \in \mathbb{Z}.$
\end{lemma}

\subsubsection{Limited AF update for cell-averages}
\par
Next, we consider, for a parameter $\theta_{\iph} \in [0, 1]$ corresponding to each interface $x = x_{\iph},$ the blending of the Active Flux cell-average update \eqref{eq:af_ca} with the low-order method \eqref{eq:loavg_sd}, written as follows
\begin{align}\label{eq:sd}
    \frac{d}{dt} \bar{\rho}_{i} & = - \frac{1}{\Delta x} \left( g(\bar{\rho}_{i})v(R_{\iph}^{LO}) -  g(\bar{\rho}_{i-1})v(R_{\imh}^{LO}) \right) - \theta_{\iph} \lambda \Delta F_{\iph} + \theta_{\imh}  \lambda \Delta F_{\imh},
\end{align} where we denote by $\Delta F_{\iph}$ the difference between the high-order \eqref{eq:af_ca} and low-order \eqref{eq:loavg_sd} flux evaluations at the interface $x_{\iph}$:  $$\Delta F_{\iph}:=   g(\rho_{\iph})v(R_{\iph}) - g(\bar{\rho}_{i})v(R_{\iph}^{LO}), \, \, i \in \mathbb{Z}.$$ Upon integrating the semi-discrete method \eqref{eq:sd} in time using an Euler-forward method \eqref{eq:euler}, we obtain 
\begin{align}\label{eq:blended_euler_avg}
   \bar{\rho_i}^{n+1}& = \bar{\rho_i}^{n+1, LO} -  \lambda\left(\theta_{\iph} \Delta F_{\iph} - \theta_{\imh} \Delta F_{\imh} \right), 
\end{align}
where $\bar{\rho_i}^{n+1, LO}$ is the low-order update obtained in \eqref{eq:lo_euler_avg}.
\begin{theorem}\label{thm:ca_limited_euler}
    Let $\bar{\rho}_{i}^{n} \in [\rho_{\min}, \rho_{\max}] \subseteq [0, \rho_{\mathrm{max}}]$ for all $i \in \mathbb{Z}$ and  $d_{i} := \min\{\rho_{\max} - \bar{\rho}_{i}^{n+1, LO},   \bar{\rho}_{i}^{n+1, LO} - \rho_{\min}\},$ where $\bar{\rho}_{i}^{n+1, LO}$ is the low-order cell-average update obtained by \eqref{eq:lo_euler_avg}. If the blending coefficients $\{\theta_{\iph}\}_{i \in \mathbb{Z}}$ in \eqref{eq:sd} are chosen to be
\begin{align}\label{eq:blendingcoeff_ca}
    \theta_{\iph} := \min\left\{ \frac{1}{2\lambda \abs{\Delta F_{\iph}}} \min\{{d_i, d_{i+1}}\}, 1 \right\},
    \end{align} 
then under the CFL condition \eqref{eq:cfl},  the Euler forward update \eqref{eq:blended_euler_avg} of the limited semi-discrete Active Flux cell-average formula \eqref{eq:sd}, satisfies the discrete global maximum principle
 \begin{align}
 \rho_{\min} \leq \bar{\rho_i}^{n+1}  &\leq \rho_{\max},  
\end{align}
for all $i \in \mathbb{Z}.$
\end{theorem}
\begin{proof} Applying \eqref{eq:blendingcoeff_ca} to \eqref{eq:sd}, we obtain the upper bound
    \begin{align}
 \bar{\rho_i}^{n+1}  &\leq \bar{\rho_i}^{n+1, LO} + \frac{1}{2}\left(\rho_{\max} - \bar{\rho}_{i}^{n+1, LO} \right) + \frac{1}{2}\left(\rho_{\max} - \bar{\rho}_{i}^{n+1, LO} \right) \leq \rho_{\max}.  
\end{align} Similarly, it can be shown using \eqref{eq:blendingcoeff_ca} that $\bar{\rho_i}^{n+1} \geq \rho_{\min}.$
\end{proof}

\subsection{Limiting for point value evolution}
\subsubsection{MP-satisfying low-order update}
As the first step to obtain a bound preserving update for the point values, we consider a low-order Active Flux discretization of  \eqref{eq:af_ptupdate} of the form
\begin{align}\label{eq:af_pt_lo}
    \frac{d}{dt} {\rho}_{\iph}(t) & = - g^{\prime}(\rho_{\iph})v(\hat{R}_{\iph}^{LO}) \frac{(\rho_{\iph} - \rho_{\imh})}{\Delta x} - g(\rho_{\iph})v^{\prime}(\hat{R}_{\iph}^{LO}) (\partial_x R^{LO})_{\iph}, 
\end{align} where we consider a low-order approximation of the convolution obtained using the interface point values $\{\rho_{\iph}\}_{i \in \mathbb{Z}},$ given by \begin{align}\label{e:conv_lo_pt}
    \hat{R}_{\iph}^{LO} &:= \Delta x \sum_{k = 0 }^{N-1} w_\eta^k \rho_{\iph +k}, \end{align} 
    with weights as in \eqref{eq:weights} and a low-order approximation of the spatial derivative of the convolution given by
    \begin{align}\label{eq:conv_der_lo}
 (\partial_x R^{LO})_{\iph} &:=  \frac{1}{\Delta x} \left(\hat{R}_{i+\frac{3}{2}}^{LO} -\hat{R}_{\iph}^{LO} \right).
\end{align}
An Euler-forward time update \eqref{eq:euler} of \eqref{eq:af_pt_lo} yields
\begin{align}
    {\rho}_{\iph}^{n+1, LO}  
 &= {\rho}_{\iph}^{n} + \Delta t \left( - g^{\prime}(\rho_{\iph})v(\hat{R}_{\iph}^{LO}) \frac{(\rho_{\iph} - \rho_{\imh})}{\Delta x} - g(\rho_{\iph})v^{\prime}(\hat{R}_{\iph}^{LO}) (\partial_x R^{LO})_{\iph} \right) \label{eq:pt_lo_euler}
\end{align} 
Next, we show that the low-order point value update formula \eqref{eq:pt_lo_euler} is bound-preserving.
\begin{theorem}\label{thm:pt_lo_euler}
    Let $\rho_{\iph}^n \in [\rho_{\min}, \rho_{\max}] \subseteq [0, \rho_{\mathrm{max}}]$ for all $i \in \mathbb{Z}.$  Then, under the CFL condition \eqref{eq:cfl},
    the low-order Euler forward update \eqref{eq:pt_lo_euler} satisfies \begin{align}
         \rho_{\min} \leq \rho_{\iph}^{n+1, LO} \leq \rho_{\max}, 
    \end{align} for all $i \in \mathbb{Z}.$
\end{theorem}
\begin{proof}
    First, we rewrite the Euler forward update \eqref{eq:pt_lo_euler} in the form 
    \begin{align}
    {\rho}_{\iph}^{n+1, LO}  
    & 
    =\left(1 - \lambda g^{\prime}(\rho_{\iph}^{n})v(\hat{R}^{LO}_{\iph})\right){\rho}_{\iph}^{n} +   \left(\lambda g^{\prime}(\rho_{\iph}^{n})v(\hat{R}^{LO}_{\iph}) \right)\rho_{\imh}^{n} \label{eq:pt_lo_euler_pf} \\
    & \spc - \lambda g(\rho_{\iph})v^{\prime}(\hat{R}_{\iph}^{LO}) \left( \hat{R}_{i+\frac{3}{2}}^{LO} -\hat{R}_{\iph}^{LO} \right).  \nonumber
\end{align} 
Now, the term $\hat{R}_{i+\frac{3}{2}}^{LO} -\hat{R}_{\iph}^{LO}$ in \eqref{eq:pt_lo_euler_pf} can be rearranged upon applying summation by parts  as
\begin{align}
    \hat{R}_{i+\frac{3}{2}}^{LO} -\hat{R}_{\iph}^{LO} &= \Delta x \sum_{k = 0 }^{N-1} w_\eta^k \left(\rho_{i + \frac{3}{2}+ k} -  \rho_{\iph +k} \right) \nonumber  \\
    & =  -\Delta x w_{\eta}^0 \rho_{\iph} +    \Delta x w_{\eta}^{N-1} \rho_{\iph+N} +  \Delta x\sum_{k=1}^{N-1} \left(w_{\eta}^{k-1} - w_{\eta}^{k} \right) \rho_{\iph +k }.
\end{align}
Further, defining $b_{k}:= \begin{cases}
    w_{\eta}^{k-1} - w_{\eta}^{k}, \quad  \mbox{if} \, 1 \leq k \leq N-1\\
    w_{\eta}^{N-1}, \quad  \mbox{if} \, k = N
\end{cases},$ and observing that \begin{align*}
     \sum_{k=1}^{N} b_k  = w_\eta^0,
\end{align*} we can write 
\begin{align}
    \hat{R}_{i+\frac{3}{2}}^{LO} -\hat{R}_{\iph}^{LO} &=  -\Delta x w_{\eta}^0 \rho_{\iph} +  \Delta x\sum_{k=1}^{N} b_k \rho_{\iph +k } \nonumber \\
    & =  \left(- \Delta x\sum_{k=1}^{N} b_k\right)\rho_{\iph} +  \Delta x\sum_{k=1}^{N} b_k \rho_{\iph +k }. \label{eq:lo_Rdif_pt}
\end{align} 
We note that $b_{k} \geq 0$ for $k \in \{1, 2, \dots, N\},$ since $w_\eta$ is a non-increasing function (see the hypotheses in Section \ref{sec:traffic}). Finally, substituting the identity \eqref{eq:lo_Rdif_pt} in \eqref{eq:pt_lo_euler_pf} yields
 \begin{align}
    {\rho}_{\iph}^{n+1, LO}  
    & = \left(1 - \lambda g^{\prime}(\rho_{\iph}^{n})v(\hat{R}_{\iph}) + \lambda \Delta xg(\rho_{\iph})v^{\prime}(\hat{R}_{\iph}^{LO}) \sum_{k=1}^{N} b_k\right){\rho}_{\iph}^{n} +   \left(\lambda g^{\prime}(\rho_{\iph}^{n})v(\hat{R}_{\iph}^{LO}) \right)\rho_{\imh}^{n} \label{eq:pt_lo_euler_pf_b}\\
    & \spc - \lambda g(\rho_{\iph})v^{\prime}(\hat{R}_{\iph}^{LO})  \Delta x\sum_{k=1}^{N} b_k \rho_{\iph +k }.  \nonumber
\end{align} Recollecting the hypotheses on $v$ and $g$ given in Section \ref{sec:traffic} and by the CFL condition \eqref{eq:cfl}, it is clear that \eqref{eq:pt_lo_euler_pf_b} is a convex combination of the values $\{\rho_{\jph}\}_{j =i-1}^{N},$ which by assumption are in $[\rho_{\min}, \rho_{\max}].$ This completes the proof.
\end{proof}
\subsubsection{Limited AF update for point values}
Next, using a parameter $\gamma_{\iph} \in [0,1],$ we blend the semi-discrete point-update formulas of high-order Active Flux \eqref{eq:af_pt} and the low-order bound-preserving update \eqref{eq:af_pt_lo} as follows
\begin{align}\label{eq:af_pt_blend}
\frac{d}{dt} {\rho}_{\iph}(t) & = - g^{\prime}(\rho_{\iph})v(R_{\iph}^{LO}) \frac{(\rho_{\iph} - \rho_{\imh})}{\Delta x} - g(\rho_{\iph})v^{\prime}(R_{\iph}^{LO}) (\partial_x R^{LO})_{\iph}  +\gamma_{\iph} \Delta \mathcal{L}_{\iph},
\end{align}
where for $i \in \mathbb{Z},$ we denote
\begin{align*}
    \Delta \mathcal{L}_{\iph} &:=  -g^{\prime}(\rho_{\iph})v({R}_{\iph}) \left(\frac{\partial}{\partial x}\tilde{\rho}\right)_{\iph}^{+}  - g(\rho_{\iph})v^{\prime}(R_{\iph}) (\partial_x R)_{\iph} \\ & \spc + g^{\prime}(\rho_{\iph})v(\hat{R}_{\iph}^{LO}) \frac{(\rho_{\iph} - \rho_{\imh})}{\Delta x} +  g(\rho_{\iph})v^{\prime}(\hat{R}_{\iph}^{LO}) (\partial_x R^{LO})_{\iph} . \nonumber
\end{align*}
Now, considering an Euler forward update of \eqref{eq:af_pt_blend}, we get 
\begin{align}\label{eq:af_pt_blended}
    {\rho}_{\iph}^{n+1} & =  {\rho}_{\iph}^{LO, n+1} +\gamma_{\iph} \Delta t \Delta\mathcal{L}_{\iph},
\end{align}
where ${\rho}_{\iph}^{LO, n+1}$ is the low-order update obtained in \eqref{eq:pt_lo_euler}.
\begin{theorem}\label{thm:euler_limited}
    Let $\rho_{\iph}^n \in [\rho_{\min}, \rho_{\max}] \subseteq [0, \rho_{\mathrm{max}}],$ for all $i \in \mathbb{Z}$ and the parameter $\gamma_{\iph}$ in \eqref{eq:af_pt_blend} be chosen as follows   
\begin{align}\label{eq:blendcoeff_pt}
    \gamma_{\iph} := \min\left\{ \frac{1}{\Delta t \abs{\Delta \mathcal{L}_{\iph}}} \min \{ \rho_{\max} - {\rho}_{\iph}^{LO, n+1}, {\rho}_{\iph}^{LO, n+1} - \rho_{\min} \}, 1 \right\}.
\end{align}
Then, under the CFL condition \eqref{eq:cfl}, the Euler-forward update \eqref{eq:af_pt_blended} of the limited semi-discrete point evolution formula \eqref{eq:af_pt_blend} satisfies the discrete global maximum principle
\begin{align}
    \rho_{\min} \leq \rho_{\iph}^{n+1} \leq \rho_{\max},
\end{align} for all $i \in \mathbb{Z}.$
\end{theorem}

\begin{theorem}\label{thm:af_maxpri}
    Let the discretization of the initial datum satisfy $\rho_{\iph}^0, \bar{\rho}_{i}^0 \in [\rho_{\min}, \rho_{\max}] \subseteq [0, \rho_{\mathrm{max}}],$ for all $i \in \mathbb{Z}.$ Then, under the CFL condition \eqref{eq:cfl}, the limited semi-discrete Active Flux method \eqref{eq:sd}, \eqref{eq:af_pt_blend} with blending coefficients \eqref{eq:blendingcoeff_ca}, \eqref{eq:blendcoeff_pt} integrated in time using the SSPRK-3 time-stepping \eqref{eq:ssprk3} satisfies the discrete global maximum principle
    \begin{align}
    \rho_{\min} \leq \bar{\rho}_{i}^{n}, \rho_{\iph}^{n}\leq \rho_{\max},
\end{align} for all $i \in \mathbb{Z},$ and for all  $n > 0.$
\end{theorem}
\begin{proof}
     By Theorems \ref{thm:ca_limited_euler} and \ref{thm:euler_limited}, each Euler-forward step \eqref{eq:euler} satisfies the discrete global maximum principle. Since the SSPRK-3 time-stepping \eqref{eq:ssprk3} is a convex combination of Euler-forward  steps, the result is immediate.
\end{proof}

\section{Extension to higher-order accuracy}\label{sec:af5}
Extension of the Active  method to orders of accuracy higher than three has been studied for local conservation laws in \cite{abgrall_barsukow2023, barsukow_lisa26}. One way to achieve higher-order of spatial accuracy is by considering additional point values as degrees of freedom (see \cite{abgrall_barsukow2023}). Consider, in the interior of each cell $C_i,$ $m$ additional points at positions given by
$$x_{i,j} := x_{\imh} + \zeta_{j} \Delta x,$$ where 
$\zeta_{j} \in (0,1), \, \, {j \in \{1, \dots, m\}}.$ Denoting the point values at these $m$ points as $\rho_{i,j}(t) \, \, {j \in \{1, \dots, m\}},$ this will lead to a reconstruction polynomial $\tilde{\rho}_i$ (see Section \ref{sec:af_recon}) of degree $m+2$ in each cell and consequently an Active Flux method of spatial accuracy $\mathcal{O}((\Delta x)^{m+3}).$ Here, we restrict ourselves to the construction of a fifth-order method and the corresponding limiting procedure. The extension to higher orders of accuracy can be achieved in an entirely similar fashion.
\subsection{Fifth-order AF method}
To obtain spatial accuracy of order five, in each cell $C_i,$ $i \in \mathbb{Z},$ we consider two additional interior points 
    $x_{i,1}=x_{\imh} + \zeta_{1}\Delta x, \, \,  x_{i,2} = x_{\imh} + \zeta_{2} \Delta x$
  and the corresponding point values $\rho_{i,1} \, \mbox{and} \, \rho_{i,2},$ as additional degrees of freedom corresponding to the cell $C_i.$  In particular, we choose $ \zeta_{1} = a := \frac{1}{2}\left(1 - \sqrt{\frac{3}{5}} \right), \, \zeta_2 = 1-a$ so that the interior degrees of freedom together with the cell-center value $\rho_i^c$, correspond to the three-point Gauss-Legendre quadrature points. This ensures that the quadrature rule used to approximate the convolution terms makes use of the available degrees of freedom, as we will describe below. In the following, for the sake of simplicity, we only describe the fifth-order method  for the traffic flow model described in Section \ref{sec:traffic}. The method for the sedimentation model described in \eqref{sec:sed} is the same, but with the  range of the summation in the convolution terms adjusted appropriately.  \par
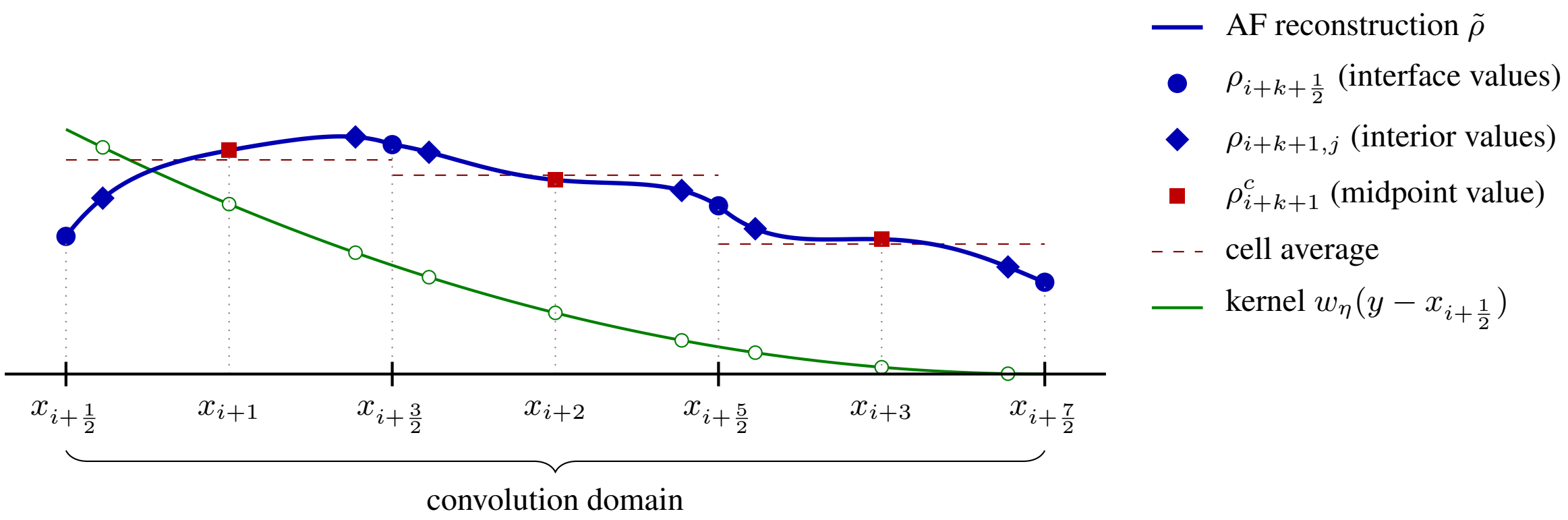
\begin{figure}[t]
\centering
\begin{tikzpicture}[
    >=Stealth,
    every node/.style={font=\small},
    iface/.style={circle,fill=blue!70!black,inner sep=1.9pt},     
    intp/.style={diamond,fill=blue!70!black,inner sep=1.7pt},     
    mid/.style={rectangle,fill=red!75!black,inner sep=2.1pt},     
    kpt/.style={circle,draw=green!50!black,fill=white,inner sep=1.3pt}, 
]

\def\dx{3.2}          
\def\N{3}             
\def\vs{1.5}          
\def\ws{2.4}          
\pgfmathsetmacro{\L}{\N*\dx}
\pgfmathsetmacro{\a}{0.5*(1-sqrt(0.6))}   
\pgfmathsetmacro{\b}{1-\a}                
\pgfmathsetmacro{\kk}{0.1*sqrt(0.6)}      

\draw[green!50!black,thick,domain=0:\L,samples=60,smooth]
    plot (\x,{\ws*(1-\x/\L)^2});
\foreach \k in {0,...,\numexpr\N-1\relax}{
  \foreach \s in {\a,0.5,\b}{
    \pgfmathsetmacro{\xx}{(\k+\s)*\dx}
    \node[kpt] at (\xx,{\ws*(1-\xx/\L)^2}) {};
  }
}

\foreach \k/\rl/\ra/\rb/\rr/\ua in {0/0.9/1.15/1.55/1.5/1.40,
                                    1/1.5/1.45/1.20/1.1/1.30,
                                    2/1.1/0.95/0.70/0.6/0.85}{
    \pgfmathsetmacro{\xl}{\k*\dx}
    \pgfmathsetmacro{\cq}{60*(\ua-(-(\rl+\rr)/3+5*(\ra+\rb)/6))}
    \pgfmathsetmacro{\rc}{-0.75*(\rl+\rr)+1.25*(\ra+\rb)+0.0375*\cq}
    \draw[red!50!black,dashed,thin] (\xl,{\vs*\ua}) -- (\xl+\dx,{\vs*\ua});
    \draw[very thick,blue!70!black,domain=0:1,samples=60,smooth]
        plot ({\xl+\x*\dx},
              {\vs*( -10*(\rl)*(\x-\a)*(\x-\b)*(\x-1)
                     +(\ra)*\x*(\x-\b)*(\x-1)/\kk
                     -(\rb)*\x*(\x-\a)*(\x-1)/\kk
                     +10*(\rr)*\x*(\x-\a)*(\x-\b)
                     +(\cq)*\x*(\x-\a)*(\x-\b)*(\x-1) )});
    \node[mid]  at (\xl+0.5*\dx,{\vs*\rc}) {};
    \node[intp] at (\xl+\a*\dx,{\vs*\ra}) {};
    \node[intp] at (\xl+\b*\dx,{\vs*\rb}) {};
    \node[iface] at (\xl,{\vs*\rl}) {};
    \draw[dotted,gray] (\xl,0) -- (\xl,{\vs*\rl});
    \draw[dotted,gray] (\xl+0.5*\dx,0) -- (\xl+0.5*\dx,{\vs*\rc});
}
\node[iface] at (\L,{\vs*0.6}) {};
\draw[dotted,gray] (\L,0) -- (\L,{\vs*0.6});

\draw[thick] (-0.6,0) -- (\L+0.6,0);
\foreach \k/\lab in {0/{x_{i+\frac12}},1/{x_{i+\frac32}},2/{x_{i+\frac52}},
                     3/{x_{i+\frac72}}}{
    \draw[thick] (\k*\dx,-0.12) -- (\k*\dx,0.12);
    \node[below=4pt] at (\k*\dx,0) {$\lab$};
}
\foreach \k/\lab in {0/{x_{i+1}},1/{x_{i+2}},2/{x_{i+3}}}{
    \node[below=4pt] at ({(\k+0.5)*\dx},0) {$\lab$};
}

\draw[decorate,decoration={brace,mirror,amplitude=6pt}]
    (0,-0.75) -- (\L,-0.75) node[midway,below=7pt]
    {convolution domain};

\begin{scope}[shift={(\L+1.4,3.4)}]
  \draw[very thick,blue!70!black] (-0.35,0) -- (0.15,0);
  \node[anchor=west] at (0.25,0) {AF reconstruction $\tilde\rho$};
  \node[iface] at (-0.1,-0.55) {};
  \node[anchor=west] at (0.25,-0.55) {$\rho_{i+k+\frac12}$ (interface values)};
  \node[intp] at (-0.1,-1.1) {};
  \node[anchor=west] at (0.25,-1.1) {$\rho_{i+k+1,j}$ (interior values)};
  \node[mid] at (-0.1,-1.65) {};
  \node[anchor=west] at (0.25,-1.65) {$\rho^{c}_{i+k+1}$ (midpoint value)};
  \draw[red!50!black,dashed] (-0.35,-2.2) -- (0.15,-2.2);
  \node[anchor=west] at (0.25,-2.2) {cell average};
  \draw[green!50!black,thick] (-0.35,-2.75) -- (0.15,-2.75);
  \node[anchor=west] at (0.25,-2.75) {kernel $w_\eta(y-x_{i+\frac12})$};
\end{scope}

\end{tikzpicture}
\caption{A representation of the stencil $[x_{i+\frac12},x_{i+\frac12}+\eta]$ used for computing the convolution term \eqref{eq:conv_5th} with $\eta=3\Delta x.$
In each cell, the reconstruction $\tilde\rho$ is the polynomial determined by the two
interface values (circles), the two interior values at $x_{i+k+\frac12}+C_j\Delta x$ (diamonds)
and the cell average (dashed). The 3-point Gauss--Legendre nodes (interior values and the
midpoint value $\rho^c_{i+k+1}$) are the quadrature nodes, at which the kernel
(green) is sampled to obtain the weights.}
\label{fig:conv_stencil_af5}
\end{figure}

 In each cell $C_i,$ we consider the unique polynomial $\tilde{\rho}_i$  of degree four, satisfying the five relations
    \begin{align}\label{eq:af5_recon}
        \tilde{\rho}_{i}(x_{i \pm \half}) = {\rho}_{i \pm \half}, \quad  \tilde{\rho}_{i}(x_{i,1}) = {\rho}_{i,1}, \quad \tilde{\rho}_{i}(x_{i,2}) = \rho_{i,2}, \quad  \frac{1}{\Delta x}\int_{x_{\imh}}^{\iph} \tilde{\rho}_{i}(x) \dif x = \bar{\rho}_{i}.
\end{align} The existence of the unique polynomial satisfying \eqref{eq:af5_recon} has been established in Theorem 4.1 of \cite{abgrall_barsukow2023}. This leads to a globally continuous reconstruction of the numerical solution given by
\begin{align}
    \tilde{\rho}(x) = \tilde{\rho}_{i}(x), \quad \mbox{for} \, x \in [x_{\imh}, x_{\iph}). \label{eq:afrecon_global_af5}
\end{align} Since the interior degrees of freedom ${\rho}_{i,j}, \, j \in \{1,2\}$ coincide with the 3-point Gauss-Legendre nodes, the convolution term
\eqref{eq: conv_traffic} for the traffic flow model (Section \ref{sec:traffic})  can be approximated with the 3-point Gauss-Legendre quadrature formula, which only involves the point values
and the midpoint values of the reconstruction, as follows
\begin{align}\label{eq:conv_5th}
    R_{\iph} &:= \Delta x\sum_{k=0}^{N-1}\left( \omega_1\,
   w_{\eta}^{k, \zeta_{1}}\,\rho_{i+k+1,1} +   \omega_2\,
   w_{\eta}^{k+\half}\,\rho^{c}_{i+k+1} +  \omega_3\,
   w_{\eta}^{k, \zeta_{2}}\,\rho_{i+k+1,2}  \right),
\end{align}
where $w_{\eta}^{k, \zeta_{j}} := w_{\eta}\big((k+\zeta_{j})\Delta x\big)$ for $j=1,2,$ $k \in \{0,1, \dots, N-1\}$ and the Gauss weights on $[0,1]$ are given by $\omega_1=\omega_3=\tfrac{5}{18},\, \omega_2=\tfrac49.$
A representation of the stencil used in the evaluation of \eqref{eq:conv_5th} is given in Figure \ref{fig:conv_stencil_af5}. While computing the convolution term \eqref{eq:conv_5th}, we repeat the procedure in  Remark \ref{eq:zhangshu} for the midpoint values $\rho^{c}_{i+k+1},$ $k \in \{0, \dots, N-1\}$ when required and also the normalization procedure in Remark \ref{rem:conv_normal}.

\par
Now, for the update of the cell-average, we use the same semi-discrete evolution formula \eqref{eq:af_ca} as for the third-order method
\begin{align}\label{eq:af_ca_5th}
    \frac{d}{dt} \bar{\rho}_{i}(t) & = - \frac{1}{\Delta x} \left( g(\rho_{\iph})v(R_{\iph}) -  g(\rho_{\imh})v(R_{\imh}) \right),
\end{align} with $\{R_{\iph}\}_{i \in \mathbb{Z}}$ as defined in \eqref{eq:conv_5th}. Further, the interface point values $\{\rho_{\iph}\}_{i \in \mathbb{Z}}$ are evolved using the same formula \eqref{eq:af_ptupdate_b} as for the third-order method \begin{align}\label{eq:af5_pt_5th}
    \frac{d}{dt} {\rho}_{\iph}(t) & = -\left( \left(g^{\prime}(\rho_{\iph})v(R_{\iph})\right)_{+} \left(\frac{\partial}{\partial x}\tilde{\rho}\right)_{\iph}^{ +}+ \left(g^{\prime}(\rho_{\iph})v(R_{\iph})\right)_{-} \left(\frac{\partial}{\partial x}\tilde{\rho}\right)_{\iph}^{ -} \right. \\ & \spc  \spc \left. +  g(\rho_{\iph})v^{\prime}(R_{\iph}) (\partial_x R)_{\iph} \right), \nonumber
\end{align} where $\left(\frac{\partial}{\partial x}\tilde{\rho}\right)_{\iph}^{\pm}$ is defined as in \eqref{eq:recon_der} with $\tilde{\rho}$ now denoting the reconstruction polynomial  of degree four defined by \eqref{eq:afrecon_global_af5} and $R_{\iph}$ is as defined in \eqref{eq:conv_5th}. Analogously, to discretize the derivative of the convolution term \eqref{eq: conv_traffic}, we recollect \eqref{conv_der_leibniz} and use the 3-point Gauss-Legendre quadrature as follows
\begin{align}\label{eq:convx_5th}
    (\partial_x R)_{\iph} &:= w_\eta^{N}\,\rho_{i+N+\frac12}-w_\eta^{0}\,\rho_{i+\frac12} \\ & \spc
    -\Delta x\sum_{k=0}^{N-1}\left( \omega_1\,
   {w'}_{\eta, k, \zeta_{1}}\,\rho_{i+k+1,1} +   \omega_2\,
   {w'}_{\eta, k+\half}\,\rho^{c}_{i+k+1} +  \omega_3\,
   {w'}_{\eta, k, \zeta_{2}}\,\rho_{i+k+1,2}  \right), \nonumber
\end{align} where ${w'}_{\eta, k, \zeta_{j}} := {w'}_{\eta}\big((k+\zeta_{j})\Delta x\big)$ for $j=1,2$ and
${w'}_{\eta, k+\half} := {w'}_{\eta}\big((k+\tfrac12)\Delta x\big).$
\par
The interior point values $\rho_{i,j},$ $j \in \{1, 2\}$  are updated using the formula \begin{align}\label{eq:af5_ptint_5th}
    \frac{d}{dt} {\rho}_{i,j}(t) & = -\left( g^{\prime}(\rho_{ij})v(R_{i,j}) \left(\frac{\partial}{\partial x}\tilde{\rho}\right)_{i,j}  +  g(\rho_{i,j})v^{\prime}(R_{i,j}) (\partial_x R)_{i,j} \right),
\end{align} where $\big(\tfrac{\partial}{\partial x}\tilde\rho\big)_{i,j}:=\tilde\rho_i'(x_{i,j})$ is the derivative of the
reconstruction $\tilde{\rho}_{i}$ in the cell. Since $\eta=N\Delta x$, the interval $[x_{i,j},x_{i,j}+\eta]$ consists of the partial cell
$[x_{i,j},x_{\iph}]$, the full cells $C_{i+1},\dots,C_{i+N-1}$ and the partial cell
$[x_{i+N-\half},x_{i+N,j}]$. Now, for the convolution \eqref{eq: conv_traffic} corresponding to the traffic flow model (Section \ref{sec:traffic}),  using the same quadrature as in \eqref{eq:conv_5th}, and using 
 the Gauss-Legendre quadrature rule scaled with respect to their lengths on the partial cells, we obtain
\begin{align}
  R_{i,j} := \Delta x\Bigg[\,&(1-\zeta_j)\sum_{g=1}^{3}\omega_g\,
        w_\eta\big((1-\zeta_j)\xi_g\Delta x\big)\,
        \tilde\rho_i\big(x_{i,j}+(1-\zeta_j)\xi_g\Delta x\big)\nonumber\\
  &+\sum_{k=1}^{N-1}\Big(\omega_1\,w_\eta^{k,j,1}\,\rho_{i+k,1}+\omega_2\,w_\eta^{k,j,2}\,\rho^{c}_{i+k}
        +\omega_3\,w_\eta^{k,j,3}\,\rho_{i+k,2}\Big)\nonumber\\
  &+\zeta_j\sum_{g=1}^{3}\omega_g\,
        w_\eta\big((N-\zeta_j+\zeta_j\xi_g)\Delta x\big)\,
        \tilde\rho_{i+N}\big(x_{i+N-\half}+\zeta_j\xi_g\Delta x\big)\Bigg],\label{eq:convij_5th}
\end{align}
where $\xi_1=\zeta_1$, $\xi_2=\tfrac12$, $\xi_3=\zeta_2$ are the Gauss--Legendre nodes on $[0,1]$ and
$w_\eta^{k,j,g}:=w_\eta\big((k-\zeta_j+\xi_g)\Delta x\big)$. Since $x_{i,j}+\eta=x_{i+N,j}$, recollecting \eqref{conv_der_leibniz} we write
\begin{equation}\label{eq:convxij_5th}
  (\partial_xR)_{i,j} := w_\eta^{N}\,\rho_{i+N,j}-w_\eta^{0}\,\rho_{i,j}-\widetilde R_{i,j},
\end{equation}
where $\widetilde R_{i,j}$ is given by the right-hand side of \eqref{eq:convij_5th} with $w_\eta$
replaced by $w_\eta'$. The formulas \eqref{eq:af_ca_5th}, \eqref{eq:af5_pt_5th} and  \eqref{eq:af5_ptint_5th} together constitute a fifth-order Active Flux method. To obtain a fully-discrete fifth-order method,  \eqref{eq:af_ca_5th}, \eqref{eq:af5_pt_5th} and  \eqref{eq:af5_ptint_5th} can be integrated in time using the SSPRK-3 method \eqref{eq:ssprk3}, but with the time-step $\Delta t$ chosen small enough so that the global error is bounded above by $\mathcal{O}((\Delta x)^5).$

\subsection{Limiting} To ensure that the fifth-order method is MP-satisfying for the traffic flow model in Section \ref{sec:traffic}, we append the method with a limiting procedure. For the cell-average \eqref{eq:af_ca_5th} and interface point value \eqref{eq:af5_pt_5th} evolution formulas, we use the same limiting strategy as for the third-order method in Section \ref{sec:maxpri}. In particular, the same low-order cell-average update \eqref{eq:loavg_sd}, \eqref{eq:lo_conv} and low-order interface point value update \eqref{eq:af_pt_lo}, \eqref{e:conv_lo_pt}, \eqref{eq:conv_der_lo} are used in the convex limiting. Additionally, we need to limit the evolution of the additional interior point value degrees of freedom.  
To do this, for each $\, j \in \{1,2\},$ we consider a low-order version of \eqref{eq:af5_ptint_5th}, given by 
\begin{align}\label{eq:af_ptint_lo}
    \frac{d}{dt} {\rho}_{i,j}(t) & = - g^{\prime}(\rho_{i,j})v(R_{i,j}^{LO}) \frac{(\rho_{i,j} - \rho_{i-1,j})}{\Delta x} - g(\rho_{i,j})v^{\prime}(R_{i,j}^{LO}) (\partial_x R^{LO})_{i,j}, 
\end{align} where we consider a low-order approximation of the convolution obtained using only the corresponding interior point values $\{\rho_{i,j}\}_{i \in \mathbb{Z}},$ as follows \begin{align*}
    R_{i,j}^{LO} &:= \Delta x \sum_{k = 0 }^{N-1} w_\eta^k \rho_{i+k,j }, \end{align*} 
    where the weights are as in \eqref{eq:weights}. Further, $(\partial_x R^{LO})_{i,j}$ denotes a low-order approximation of the spatial derivative of the convolution computed as
    \begin{align*}
 (\partial_x R^{LO})_{i,j} &:=  \frac{1}{\Delta x} \left(R_{i+1, j}^{LO} -R_{i,j}^{LO} \right).
\end{align*}
Similar to Theorem \ref{thm:pt_lo_euler}, one can establish that an Euler-forward update \eqref{eq:euler} of \eqref{eq:af_ptint_lo}
\begin{align}\label{eq:af_ptint_lo_euler}
   {\rho}_{i,j}^{n+1, LO} & = {\rho}_{i,j}^{n} - \Delta t g^{\prime}(\rho_{i,j})v(R_{i,j}^{LO}) \frac{(\rho_{i,j} - \rho_{i-1,j})}{\Delta x} - \Delta t g(\rho_{i,j})v^{\prime}(R_{i,j}^{LO}) (\partial_x R^{LO})_{i,j}, 
\end{align}
satisfies the following result.
\begin{theorem}
    Let $\rho_{i,j}^n \in [\rho_{\min}, \rho_{\max}] \subseteq [0, \rho_{\mathrm{max}}],$ for all $i \in \mathbb{Z}$ and $j \in \{1,2\}.$  Then, under the CFL condition \eqref{eq:cfl}
    the low-order Euler forward update \eqref{eq:af_ptint_lo_euler} satisfies \begin{align}
         \rho_{\min} \leq \rho_{i,j}^{n+1, LO} \leq \rho_{\max}, 
    \end{align} for all $i \in \mathbb{Z}$ and $j \in \{1,2\}.$
\end{theorem}
Next, using a parameter $\gamma_{i, j} \in [0,1],$ we blend the semi-discrete point-update formulas of high-order Active Flux \eqref{eq:af5_ptint_5th} and the low-order bound-preserving update \eqref{eq:af_ptint_lo} as follows
\begin{align}\label{eq:af_intpt_blend}
\frac{d}{dt} {\rho}_{i,j}(t) & = - g^{\prime}(\rho_{i,j})v(R_{i,j}^{LO}) \frac{(\rho_{i,j} - \rho_{i-1,j})}{\Delta x} - g(\rho_{i,j})v^{\prime}(R_{i,j}^{LO}) (\partial_x R^{LO})_{i,j}  +\gamma_{i,j} \Delta \mathcal{L}_{i,j},
\end{align}
where 
\begin{align*}
   \Delta \mathcal{L}_{i,j} &:=  -\left( \left(g^{\prime}(\rho_{ij})v(R_{i,j})\right) \left(\frac{\partial}{\partial x}\tilde{\rho}\right)_{i,j}  +  g(\rho_{i,j})v^{\prime}(R_{i,j}) (\partial_x R)_{i,j} \right) \\ & \spc + g^{\prime}(\rho_{i,j})v(R_{i,j}) \frac{(\rho_{i,j} - \rho_{i-1,j})}{\Delta x} +  g(\rho_{i,j})v^{\prime}(R_{i,j}^{LO}) (\partial_x R^{LO})_{i,j}. \nonumber
\end{align*}
Now, an Euler forward update of \eqref{eq:af_intpt_blend} yields
\begin{align}\label{eq:af_ptint_blended_euler}
    {\rho}_{i,j}^{n+1} & =  {\rho}_{i,j}^{LO, n+1} +\gamma_{i,j} \Delta t \Delta \mathcal{L}_{i,j},
\end{align}
where ${\rho}_{i,j}^{LO, n+1}$ is the low-order update defined in \eqref{eq:af_ptint_lo_euler}. With a suitable choice of the blending parameter, the Euler-forward update \eqref{eq:af_ptint_blended_euler} satisfies a discrete maximum principle, as described in the following theorem.
\begin{theorem}\label{thm:euler5th}
     Let $\rho_{i,j}^{n} \in [\rho_{\min}, \rho_{\max}] \subseteq [0, \rho_{\mathrm{max}}],$ for all $i \in \mathbb{Z}$ and $j \in \{1,2\}.$ Let the parameter $\gamma_{i,j}$ in \eqref{eq:af_ptint_blended_euler} be chosen as follows   
\begin{align}
    \gamma_{i,j} :=\min\left\{\frac{1}{\Delta t \abs{\Delta \mathcal{L}_{i,j}}} \min \{ \rho_{\max} - {\rho}_{i,j}^{LO, n+1}, {\rho}_{i,j}^{LO, n+1} - \rho_{\min}\}, 1.0 \right\}.
\end{align}
Then, the Euler-forward update \eqref{eq:af_ptint_blended_euler} of the limited semi-discrete evolution formula \eqref{eq:af_intpt_blend} for the interior point values satisfies the discrete global maximum principle
\begin{align}
    \rho_{\min} \leq \rho_{i,j}^{n+1} \leq \rho_{\max},
\end{align}  for all $i \in \mathbb{Z}$ and $j \in \{1,2\}.$
\end{theorem}
Finally, it follows from Theorem \ref{thm:euler5th}, together with arguments analogous to those used in the proof of Theorem \ref{thm:af_maxpri}, that the fifth-order semi-discrete Active Flux method, equipped with the above limiting procedure and integrated in time using the SSPRK-3 method \eqref{eq:ssprk3}, satisfies the discrete global maximum principle.
 
\section{Numerical experiments}\label{sec:numerics}
We present numerical experiments to evaluate the performance of the proposed Active Flux methods. We denote the third-order and fifth-order methods respectively as AF-3 and AF-5. {The computational domain of length $L$ is divided into $M = L/\Delta x$ cells.} We denote by $\{\bar\rho_i\}_{i=1}^M,$ $\{\rho_{\iph}\}_{i=0}^{M}$ and $\{\rho_{i,j}\}_{i=1}^M, \, j \in \{1, 2\}$ respectively the cell averages, interface point values and interior point values (only for AF-5) in the computational domain. Two kinds of boundary conditions are considered. They are imposed through ghost cells $C_i$, $i\le0$ and
$i\ge M+1,$ in which the degrees of freedom
$\bar\rho_i$, $\rho_{i\pm\frac12}$ and, for AF-5, $\rho_{i,1},\rho_{i,2}$ are prescribed as follows
\begin{itemize}
  \item \emph{Periodic.} 
    For all $i\in\mathbb Z$,
    $\bar\rho_{i+M}=\bar\rho_i$, $\rho_{i+M+\frac12}=\rho_{i+\frac12}$ and $\rho_{i+M,j}=\rho_{i,j}$, $j=1,2$.
  \item \emph{Absorbing.} All degrees of freedom of
    the ghost cells are set to $\rho_{\frac12}$ for $i\le0$ and to $\rho_{M+\frac12}$ for $i\ge M+1$.
\end{itemize}
 \par
In all the experiments, the semi-discrete AF-3 and AF-5 methods are integrated in time using the SSPRK-3 method \eqref{eq:ssprk3}. The time step $\Delta t$ is chosen to satisfy $ \Delta t \leq C_\mathrm{{CFL}}\,\Delta x$
where $C_{\mathrm{CFL}}$ is such that $\displaystyle C_{\mathrm{CFL}} \leq \frac{1}{\norm{g^\prime} \norm{v} + \Delta x w_{\eta}^0 \norm{g} \norm{v^\prime}}$ in accordance with the CFL restriction derived in  Section \ref{sec:maxpri}. In particular, we use $C_\mathrm{CFL}=0.4$ for AF-3 and $C_\mathrm{CFL}=0.1$ for AF-5 in all the test cases. Additionally, to ensure that the AF-5 method attains the expected fifth-order convergence, the following stronger condition is imposed on the corresponding time-step 
\begin{equation*}
  \Delta t=C_\mathrm{CFL}\,\Delta x\Big(\frac{\Delta x}{\Delta x_0}\Big)^{2/3},
\end{equation*}
where $\Delta x_0$ is the mesh size corresponding to a fixed coarse reference mesh. This ensures that 
$\Delta t\sim\Delta x^{5/3}$ so that the temporal error is $\mathcal O(\Delta x^5)$, and
$\Delta t/\Delta x\le C_{\mathrm{CFL}}$.
\subsection{Nonlocal traffic flow}
In this section, we consider the nonlocal traffic flow model described in Section \ref{sec:traffic} with $g(\rho) = \rho$  and $v(\rho) = 1- \rho.$ Further, we consider linear, quadratic and cubic kernel functions defined on the interval $[0, \eta],$ defined respectively as follows: 
\begin{align}\label{eq:3kernels}
    w^1_\eta(x) := \frac{1}{\eta}, \quad w^2_\eta(x) := \frac{2}{\eta^2}  (\eta - x), \quad  w^3_\eta(x) := \frac{3}{2 \eta^3}(\eta^2 - x^2).
\end{align}
\begin{example}\label{ex1}(Smooth test case) To evaluate the Experimental Order of Convergence (E.O.C.) of the proposed Active Flux methods, we consider a smooth initial datum 
\begin{align}\label{ic:smooth}
    \rho_{0}(x) &:= 0.5 + 0.4 \sin(x),
\end{align} for  $x \in [-1,1]$ and evolve it up to a small time time $T = 0.15.$  Periodic boundary conditions are assumed. The reference solution is computed using the AF-5 method  with $\Delta x = 2/6400.$ For varying mesh-sizes, the  $L^1 \, \mbox{and} \,  L^\infty \, \mbox{errors}$  are computed as 
\begin{align*}
    e_1(\Delta x) \coloneqq \Delta x \sum_{j=1}^{M} \abs{\bar{\rho}^{n}_{j}- \bar{\rho}^{n, ref}_{j}}, \quad  e_\infty(\Delta x) \coloneqq \max_{j \in \{1,2, \dots, M\}}\{ \abs{\bar{\rho}^{n}_{j}- \bar{\rho}^{n, ref}_{j}}  \}
\end{align*} where ${\bar{\rho}}^n_{j} \ \mbox{and} \ {\bar{\rho}}^{n,ref}_{j}$ are the cell averages of the numerical  and the reference solutions, respectively. The experimental order of convergence (E.O.C) is now calculated as  
\begin{align*}
    \Theta_i(\Delta x) \coloneqq \log_{2}\Bigl(e_i(2\Delta x)/ e_i(\Delta x) \Bigr)
\end{align*} for $i \in \{1, \infty\}.$ The results displayed in Tables \ref{table:ex1af3} and \ref{table:eoaex1af5} for the AF-3 and AF-5 methods, respectively,  indicate that the proposed methods attain the expected order of convergence of three and five. 
\begin{table}[h!]
\centering
\begin{tabular}{|c|c|c|l|l|l|l|}
\hline
& $\Delta x$ & $L^1- \mbox{error}$ & $\Theta_1$ & $L^{\infty}- \mbox{error}$ & $\Theta_\infty$  \\ \hline
 \multirow{5}{*}{$w^1_\eta$} &  1.000000e-01 &       7.303709e-05 &               -  &      1.310967e-04 &                 - \\ \cline{2-6}
 & 5.000000e-02  &      1.084757e-05    &    2.751257 &       2.178945e-05    &      2.58893 \\ \cline{2-6}
&  2.500000e-02   &     1.477661e-06    &    2.875985   &     3.096289e-06     &     2.81501 \\ \cline{2-6}
& 1.250000e-02   &     1.922532e-07    &    2.942236    &    4.109332e-07    &      2.913564 \\ \cline{2-6}
& 6.250000e-03   &     2.450622e-08    &    2.971788    &    5.280242e-08   &       2.960228 \\ \cline{2-6}
&3.125000e-03   &     3.091791e-09  &      2.986633    &    6.687078e-09    &      2.981156 \\ \hline    
 \multirow{5}{*}{$w^2_\eta$} &  1.000000e-01    &    7.639070e-05     &          -      &  1.272902e-04        &         - \\ \cline{2-6}
 & 5.000000e-02    &    1.094913e-05  &      2.802581    &    2.068323e-05   &       2.621588 \\ \cline{2-6}
 & 2.500000e-02  &      1.504090e-06  &      2.863853   &     3.026999e-06     &     2.772501 \\ \cline{2-6}
 &1.250000e-02   &      1.957111e-07     &   2.942093    &    4.061925e-07    &      2.897653 \\ \cline{2-6}
& 6.250000e-03   &     2.499913e-08     &   2.968776     &   5.254481e-08    &      2.950543 \\ \cline{2-6}
& 3.125000e-03  &      3.159834e-09   &     2.983957    &    6.678664e-09   &       2.975917 \\ \hline

 \multirow{5}{*}{$w^3_\eta$} &
  1.000000e-01    &    1.042648e-04  &             -    &    1.508513e-04   &   - \\ \cline{2-6}
  & 5.000000e-02       & 1.151002e-05 &       3.179290   &2.155612e-05      &    2.806958 \\ \cline{2-6}
  & 2.500000e-02     &   1.491469e-06 &       2.948084     &   3.057165e-06     &     2.817831 \\ \cline{2-6}
   &1.250000e-02 &       1.927155e-07   &     2.952189     &   4.078227e-07   &       2.906180 \\ \cline{2-6}
   & 6.250000e-03   &     2.467580e-08    &    2.965304   &     5.270404e-08    &      2.951957\\ \cline{2-6}
 &   3.125000e-03     &   3.128549e-09    &    2.979531    
 & 6.690554e-09       &   2.977716 \\ \hline
\end{tabular}
\caption{Example \ref{ex1}. $L^1 \, \mbox{and} \,  L^\infty \, \mbox{errors}$ and E.O.C. corresponding to the   AF-3 method when a  smooth initial datum (\ref{ic:smooth}) is evolved up to $T=0.15$ for the three different kernel functions in \eqref{eq:3kernels} with  $\eta= 0.1.$ }
\label{table:ex1af3}
\end{table}

\begin{table}[h!]
\centering
\begin{tabular}{|c|c|l|l|l|l|}
\hline
&$\Delta x$ & $L^1- \textrm{error}$ & $\Theta_1$ & $L^{\infty}-\textrm{error}$ & $\Theta_\infty$ \\ \hline
   \multirow{4}{*}{$w^1_\eta$} & 5.000000e-02   &     4.446652e-08    &           - &       8.506589e-08 &  - \\ \cline{2-6}
  &2.500000e-02   &     1.396519e-09   &     4.992812  &      2.769360e-09    &      4.940956 \\ \cline{2-6}
  &1.250000e-02   &     4.413820e-11    &    4.983664 &        8.788074e-11          &4.977862 \\ \cline{2-6}
& 6.250000e-03  & 1.389354e-12 &       4.989542   &     2.759043e-12 &         4.993307 \\ \hline
\multirow{4}{*}{$w^2_\eta$} & 5.000000e-02   &     4.666669e-08 & -    &    8.310013e-08    & - \\ \cline{2-6}
& 2.500000e-02   &     1.468682e-09   &     4.989799    &    2.726169e-09     &     4.929904 \\ \cline{2-6}
&1.250000e-02   &     4.647871e-11   &     4.981808   &     8.689541e-11    &      4.971451 \\ \cline{2-6}
 &6.250000e-03      &  1.469435e-12   &     4.983237   &     2.738254e-12    &      4.987952 \\ \hline
\multirow{4}{*}{$w^3_\eta$} &5.000000e-02   &     4.588824e-08  &             - &       8.311023e-08           &      - \\ \cline{2-6} 
& 2.500000e-02   &     1.443737e-09   &     4.990245  &      2.726203e-09   &       4.930061 \\ \cline{2-6} 
&  1.250000e-02    &    4.566508e-11    &    4.982573    &    8.682265e-11          &4.972678 \\ \cline{2-6}
&  6.250000e-03    &    1.442400e-12  &      4.984548   &     2.729927e-12    &      4.991137 \\ \hline
\end{tabular}
\caption{Example \ref{ex1}. $L^1 \, \mbox{and} \,  L^\infty \, \mbox{errors}$ and E.O.C. corresponding to the   AF-5 method when the  smooth initial datum (\ref{ic:smooth}) is evolved up to $T=0.15$.}
\label{table:eoaex1af5}
\end{table}


\end{example}

\begin{example}\label{ex:riemann}(Non-smooth test case) We consider a test case from \cite{friedrich2019CWENO}, with a discontinuous initial datum 
\begin{align}\label{ic:riemann}
    \rho_0(x) &= \begin{cases}
        0.95, & \mbox{for} \, x \in [-0.5, 0.4],\\
        0.05, & \mbox{elsewhere}.
    \end{cases}
\end{align} defined on the domain $[-1, 1].$ The cubic kernel $w^3_\eta$ from \eqref{eq:3kernels} is used with $\eta =0.1$ and absorbing boundary conditions are imposed. The solution is evolved till $T =0.1$ using a mesh of size $\Delta x =2/800$ and is displayed in Figure \ref{fig:chalons1}. The reference solution is computed with limited AF-5 with $\Delta x =2/12800.$ Figures \ref{fig:chalons1}(a)  and \ref{fig:chalons1}(b)  show the limited AF-3 and AF-5 solutions, which are observed to satisfy the global maximum principle bounds corresponding to the initial datum \eqref{ic:riemann}. On the other hand, the AF-3 and AF-5 methods without limiting exhibit violations of the bounds as seen in Figures \ref{fig:chalons1}(c) and \ref{fig:chalons1}(d).
\begin{figure}[!tbp]
  \begin{subfigure}[b]{0.45\textwidth}
    \includegraphics[width=\textwidth]{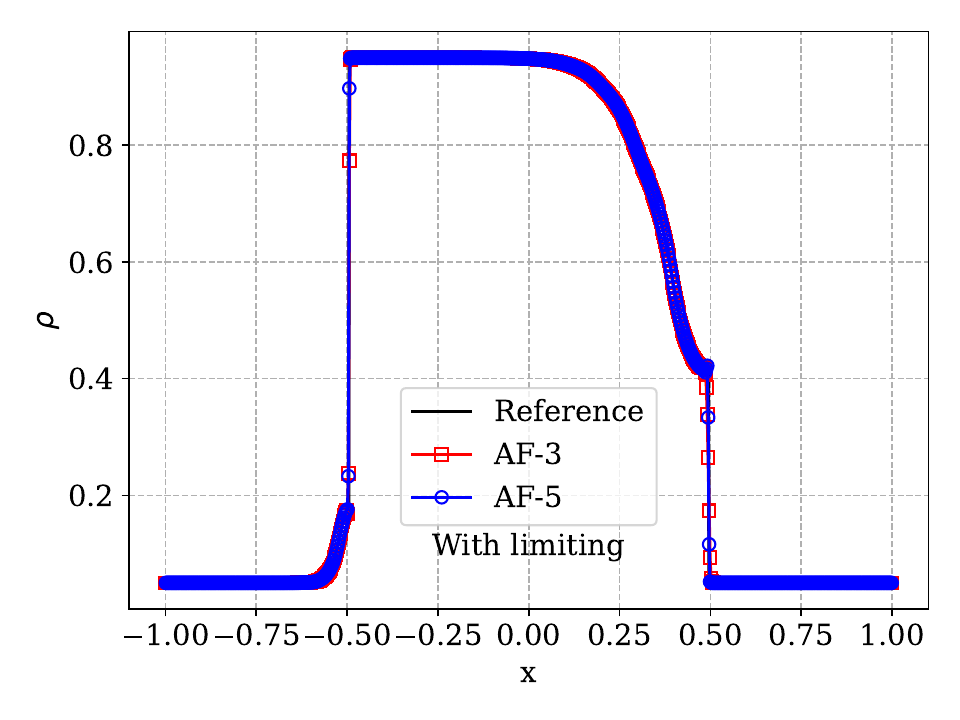}
    \caption*{(a)}
  \end{subfigure}
  \hfill
  \begin{subfigure}[b]{0.45\textwidth}
    \includegraphics[width=\textwidth]{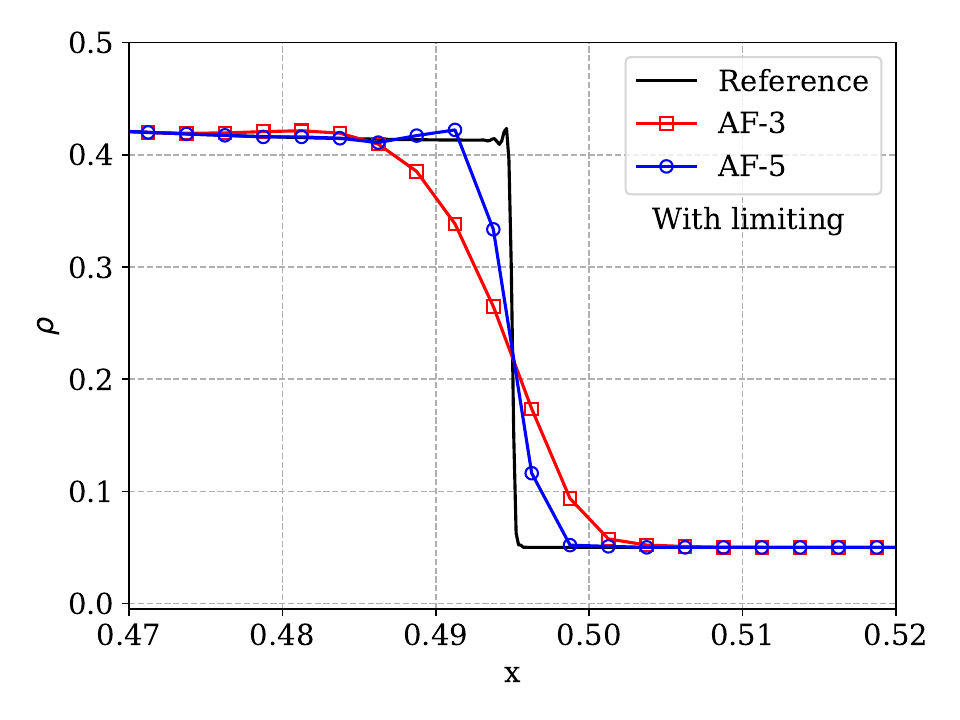}
    \caption*{(b)}
  \end{subfigure} \\
  \begin{subfigure}[b]{0.45\textwidth}
    \includegraphics[width=\textwidth]{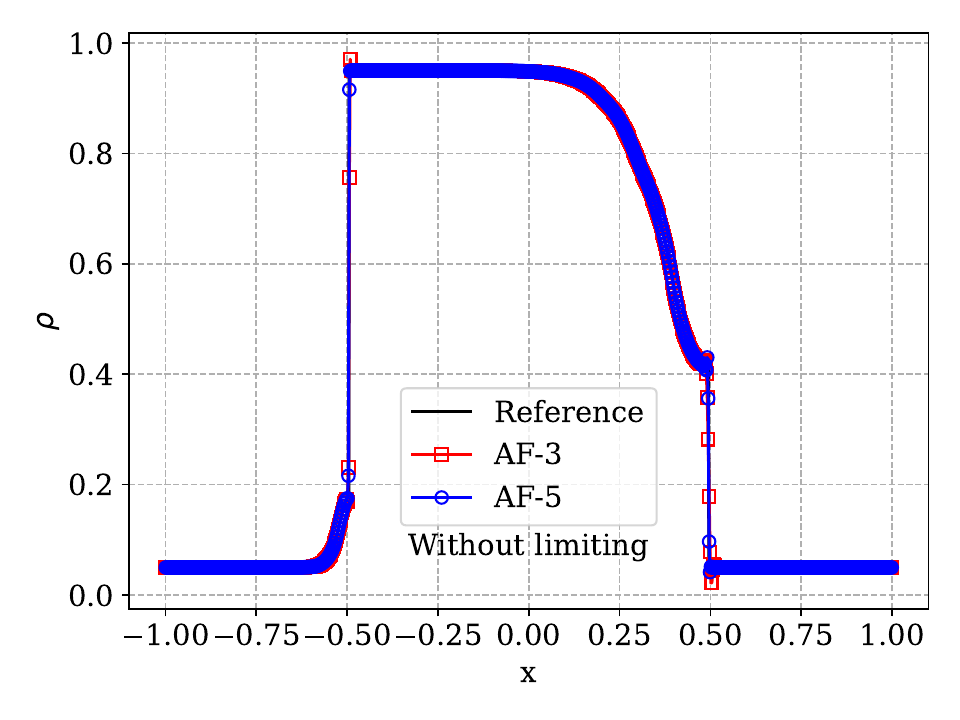}
    \caption*{(c)}
  \end{subfigure}
  \hfill
  \begin{subfigure}[b]{0.45\textwidth}
    \includegraphics[width=\textwidth]{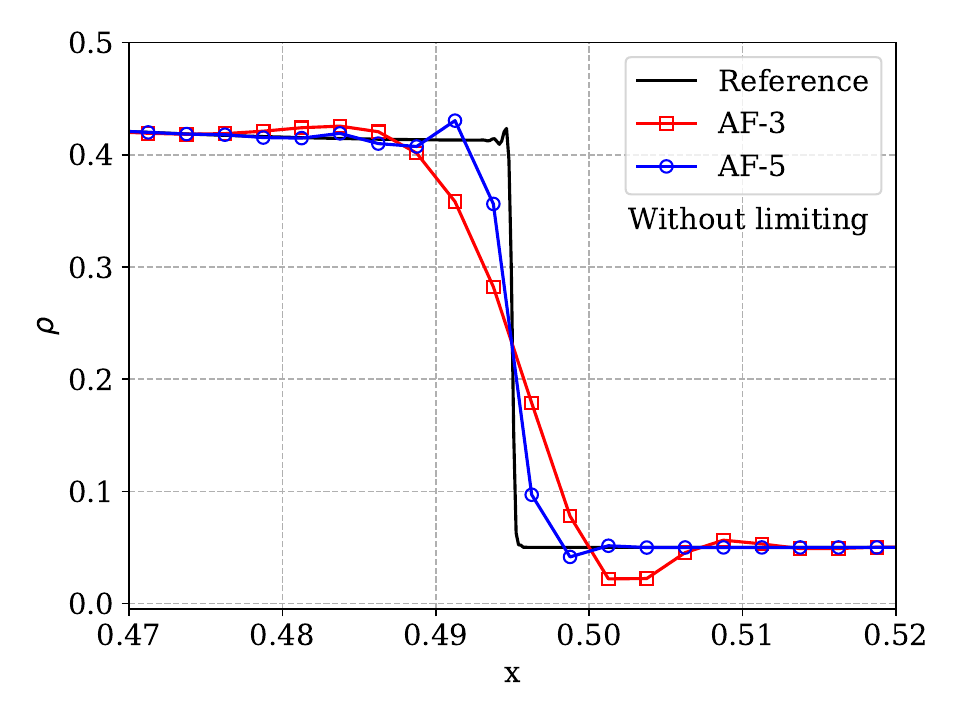}
    \caption*{(d)}
  \end{subfigure}

  \caption{Example \ref{ex:riemann}. Top row: Active Flux with limiting. Bottom row: Active Flux without limiting. Figures (a) and (c) show numerical solutions of \eqref{nonlocalequation1d} with the discontinuous initial datum (\ref{ic:riemann}) evolved using a mesh of size $\Delta x = \frac{2}{800}$ up to $T= 0.1.$ Figures  (b) and (d) show enlarged view of the region $[0.47, 0.52] $ in (a) and (c), respectively.  Undershoots can be seen for AF without limiting. } 
\label{fig:chalons1}
\end{figure}

    \begin{example}\label{ex:maxpri}(Test for maximum principle) In this test case, we consider a test similar to Section 4.3 from \cite{friedrich2019CWENO} to evaluate the maximum principle preservation of the AF methods  with and without the MP limiters. For this, we consider an initial datum with steep gradient of the form 
\begin{align}\label{ic:fr3}
    \rho_0(x) &:= \begin{cases}
        0, & \mbox{if} \,\, 0 \leq x \leq 1/8, \\
        q_1(x),  & \mbox{if}\,\, 1/8 \leq x \leq 3/8 \\
        1, & \mbox{if} \,\, 3/8 \leq x \leq  5/8 \\
         q_2(x),  & \mbox{if}\,\, 1/8 \leq x \leq 3/8 \\
        0, & \mbox{if} \,\, 7/8 \leq x \leq  1 \\
    \end{cases}
\end{align} where $q_1$ and $q_2$ are polynomials of degree 17. Absorbing boundary conditions are assumed. The kernel function is chosen to be $w_{\eta}(x)= \frac{3(\eta^{2} - x^{2})}{2\eta^{3}}$ with $\eta= 0.05.$ The numerical solutions corresponding to  $\Delta x = {1}/{40}$ evolved up to time $T=0.05$ with the Active Flux methods with (top row) and without limiting (bottom row) are shown in Figure \ref{fig:maxpri}. The reference solution is computed using the AF-5 method with $\Delta x = 1/12800.$ It is observed that when the MP-limiting is switched off, the AF-3 solution for $\rho$ drops below zero, as seen in Figure \ref{fig:maxpri}(d), whereas the limited AF methods preserve the global bounds of the initial datum. Additionally, we also observe that  the limited AF methods attain the expected E.O.C., as seen in Tables \ref{table:ex3af3} and \ref{table:ex3af5}.

  \begin{figure}[!tbp]
  \begin{subfigure}[b]{0.45\textwidth}
    \includegraphics[width=\textwidth]{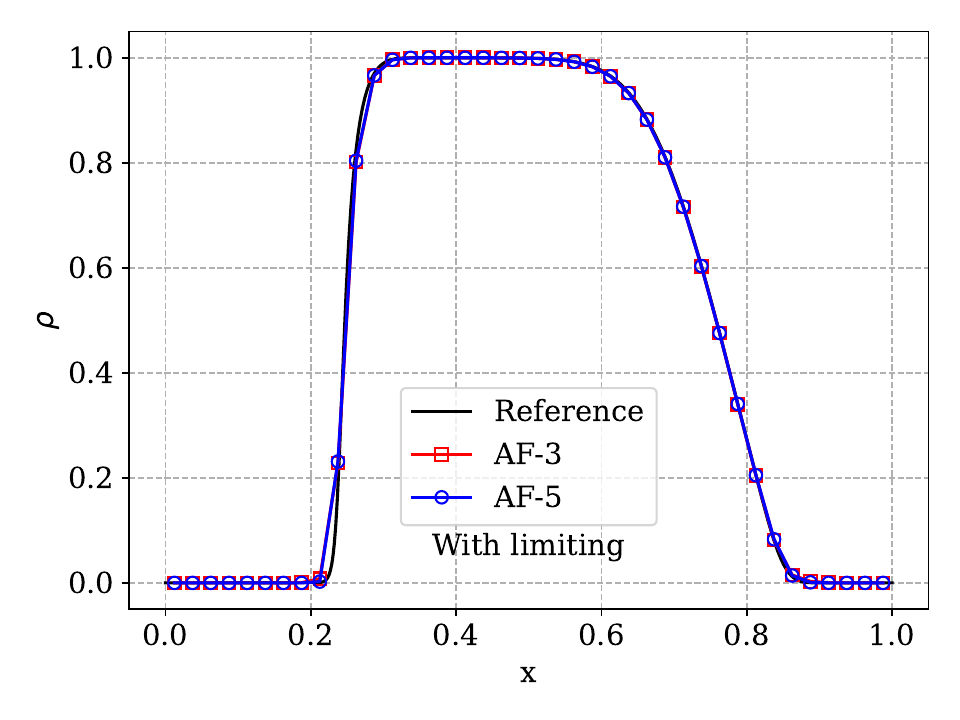}
    \caption*{(a)}
  \end{subfigure}
  \hfill
  \begin{subfigure}[b]{0.45\textwidth}
    \includegraphics[width=\textwidth]{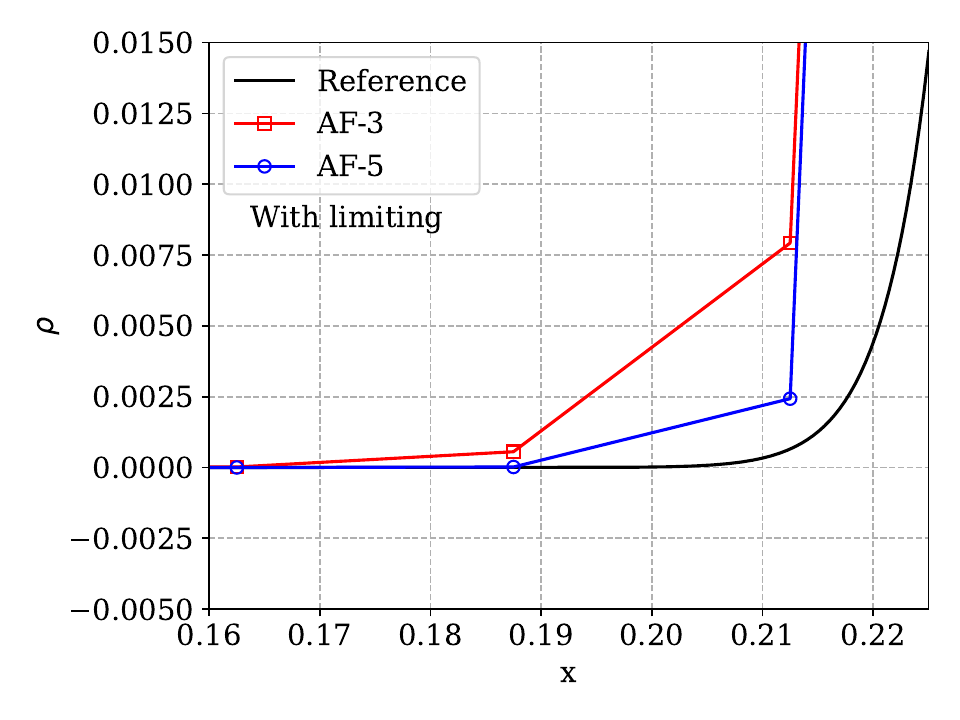}
    \caption*{(b)}
  \end{subfigure} 

  \begin{subfigure}[b]{0.45\textwidth}
    \includegraphics[width=\textwidth]{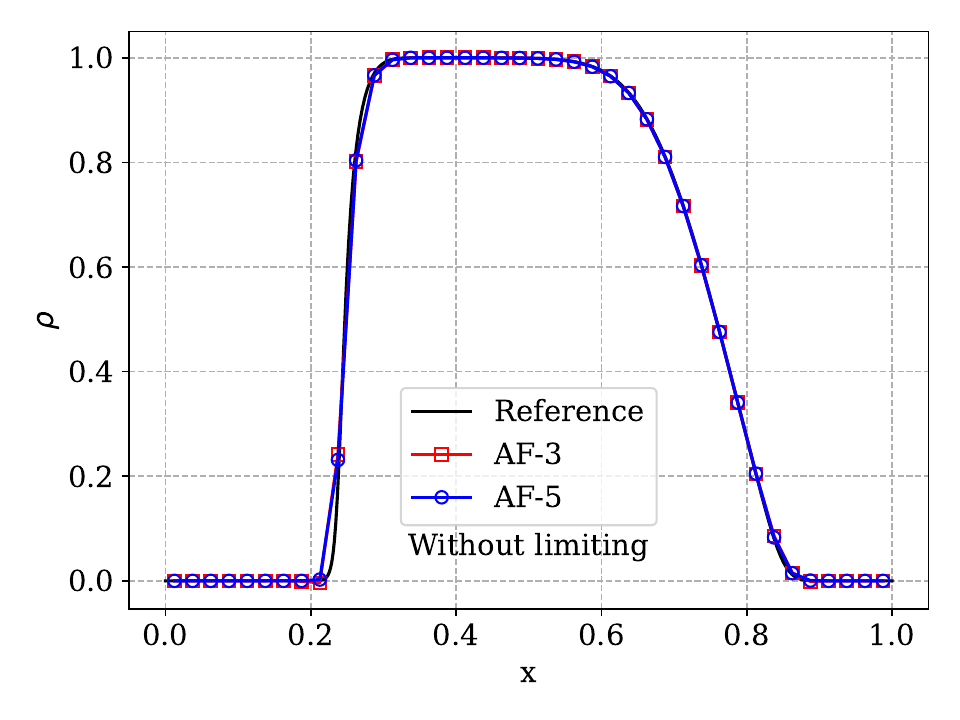}
    \caption*{(c)}
  \end{subfigure}
  \hfill
  \begin{subfigure}[b]{0.45\textwidth}
    \includegraphics[width=\textwidth]{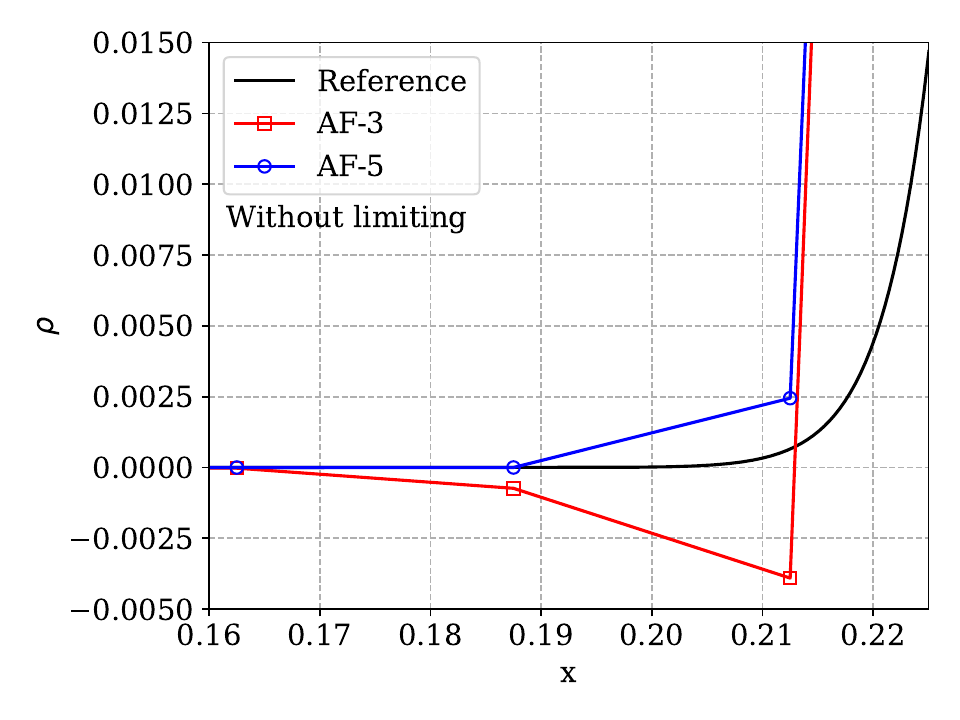}
    \caption*{(d)}
  \end{subfigure} 
  \caption{Example \ref{ex:maxpri}. Top row: Active Flux with limiting. Bottom row: Active Flux without limiting. Figures (a) and (c) show the numerical solutions of \eqref{nonlocalequation1d} obtained by evolving the initial datum (\ref{ic:fr3}) up to $T= 0.05,$ where $w_{\eta}(x)= \frac{3(\eta^{2} - x^{2})}{2\eta^{3}}$, $\eta= 0.05$,  $\Delta x = \frac{1}{40}$. Figures (b) and (d) show zoomed view of the region $[0.160, 0.225] $ in (a) and (c), respectively.} 
\label{fig:maxpri}
\end{figure}

 \begin{table}[h!]
\centering
\begin{tabular}{|c|l|l|l|l|}
\hline
$\Delta x$ & $L^1-\textrm{error}$ &$\Theta_1$ & $L^{\infty}-\textrm{error}$ & $\Theta_\infty$ \\ \hline
6.250000e-03    &    2.261067e-05  &             - &        1.086497e-03      &       -  \\ \hline
 3.125000e-03  &     3.280849e-06 &       2.784863 &       1.918478e-04 &          2.501650 \\ \hline
 1.562500e-03 &       4.390316e-07  &      2.901673 &       2.602355e-05 &          2.882073 \\ \hline
 7.812500e-04  &      5.600451e-08 &       2.970710  &      3.434477e-06 &          2.921655 \\ \hline
  3.906250e-04  &      7.080961e-09  &      2.983526  &      4.351703e-07       &   2.980438\\ \hline 
 \end{tabular}
\caption{Example \ref{ex:maxpri}. $L^1 \, \mbox{and} \,  L^\infty \, \mbox{errors}$ and E.O.C. for the limited AF-3 method.}
\label{table:ex3af3}
\end{table}

 \begin{table}[h!]
\centering
\begin{tabular}{|c|l|l|l|l|}
\hline
$\Delta x$ & $L^1-\textrm{error}$ & $\Theta_1$ & $L^{\infty}-\textrm{error}$ & $\Theta_\infty$ \\ \hline
     1.250000e-02  &      1.087466e-06   &            -  &       3.725459e-05              &   - \\ \hline
      6.250000e-03   &     2.690078e-08   &     5.337178 &       1.062334e-06   &       5.132109 \\ \hline
      3.125000e-03    &    9.430487e-10   &     4.834172 &       6.780034e-08    &      3.969801 \\ \hline
       1.562500e-03   &     1.848959e-11   &     5.672547 &       1.698314e-09   &       5.319117 \\ \hline
        7.812500e-04    &    3.149188e-13   &     5.875590 &       3.045511e-11    &      5.801275 \\ \hline
 \end{tabular}
\caption{Example \ref{ex:maxpri}. $L^1 \, \mbox{and} \,  L^\infty \, \mbox{errors}$ and E.O.C. for the limited AF-5 method.}
\label{table:ex3af5}
\end{table}

\end{example}

\end{example}

\subsection{Nonlocal sedimentation}
For the nonlocal sedimentation model described in Section \ref{sec:sed}, following \cite{friedrich2019CWENO}, we consider
the following smooth test case. \\
\begin{example}(Smooth test case)\label{ex:sedsmooth} We consider $g(\rho)=\rho(1-\rho)$ and $v(R)=(1-R)^3$, i.e.\ $\alpha=1$ and $\beta=3$ in
\eqref{hyp:sed}, and the kernel function \begin{equation}\label{eq:ex4_kernel}
  w_\eta(x)=\frac1\eta\,K\Big(\frac x\eta\Big),\qquad
  K(y)=\begin{cases}\dfrac38\Big(1-\dfrac{y^2}{4}\Big), & |y|\le2,\\[2mm] 0, & \text{otherwise},\end{cases}
\end{equation}
where $\eta=0.025$. The
convolution is evaluated over the interval $[x-2\eta,x+2\eta]$ and the initial datum is given by
\begin{equation}\label{eq:ex4_ic}
  \rho_0(x)=0.8\,\sin^{10}(\pi x),\qquad x\in[0,1].
\end{equation}
 The solution is computed up to $T=0.04$ with absorbing boundary conditions. 
The $L^1$ and $L^\infty$ errors  with respect to a
reference solution computed using the AF-5 method with mesh size $\Delta x = 1/12800$ and the corresponding E.O.C. are shown in Tables~\ref{table:sed_af3} and \ref{table:sed_af5}. We observe that the methods attain the the expected orders of convergence.

   \begin{table}[h!]
\centering
\begin{tabular}{|c|l|l|l|l|}
\hline
$\Delta x$ & $L^1-\textrm{error}$ & $\Theta_1$ & $L^{\infty}-\textrm{error}$ & $\Theta_\infty$ \\ \hline
 5.000000e-02   &     7.008821e-05   &            -    &    3.683396e-04       &          - \\ \hline
 2.500000e-02    &    1.194302e-05   &     2.553004   &     1.223126e-04     &     1.590463 \\ \hline
  1.250000e-02   &     1.917621e-06    &    2.638778 &       2.112495e-05   &       2.533553 \\ \hline
   6.250000e-03   &     2.682263e-07   &     2.837795     &   3.240213e-06     &     2.704787 \\ \hline
   3.125000e-03   &     3.557616e-08   &     2.914468    &    4.447188e-07    &      2.865123 \\ \hline
 \end{tabular}
\caption{Example \ref{ex:sedsmooth}. $L^1 \, \mbox{and} \,  L^\infty \, \mbox{errors}$ and E.O.C. for AF-3  at $T=0.04.$}
\label{table:sed_af3}
\end{table}

 \begin{table}[h!]
\centering
\begin{tabular}{|c|l|l|l|l|}
\hline
$\Delta x$ & $L^1-\textrm{error}$ & $\Theta_1$ & $L^{\infty}-\textrm{error}$ & $\Theta_\infty$ \\ \hline
 5.000000e-02  &      2.594435e-06    &           -    &    2.361907e-05  &               - \\ \hline
  2.500000e-02    &    2.067918e-08  &      6.971098    &    2.433638e-07    &      6.600694 \\ \hline
  1.250000e-02   &     7.952859e-10   &     4.700562   &     1.552301e-08    &      3.970634 \\ \hline
  6.250000e-03   &     1.868523e-11 &       5.411503    &    4.053531e-10 &         5.259085 \\ \hline
   3.125000e-03  &      4.032776e-13    &    5.533981    &    7.861850e-12    &      5.688167 \\ \hline 
\end{tabular}
\caption{Example \ref{ex:sedsmooth}. $L^1 \, \mbox{and} \,  L^\infty \, \mbox{errors}$ and E.O.C. for AF-5 at $T=0.04$. }
\label{table:sed_af5}
\end{table}

\end{example}




\section{Conclusion}
We developed Active Flux-type methods for the approximation of conservation laws with nonlocal flux. By devising two distinct limiting techniques for the cell-average and point value evolution formulas, we proved that the proposed Active Flux method satisfy a discrete maximum principle for the nonlocal traffic flow model. Further, we demonstrated the extension  of the proposed method to higher orders of accuracy by introducing additional degrees of freedom. In particular, we investigated a fifth-order AF method and extended the limiting procedure to the additional degrees of freedom. Numerical experiments indicate that the proposed Active Flux methods attain the desired order of accuracy for smooth test cases, as seen in Examples  \ref{ex1} and \ref{ex:sedsmooth}. Also, with the limiting algorithm proposed, we observed that the proposed methods preserve the discrete maximum principle, as seen in Examples \ref{ex:riemann} and \ref{ex:maxpri}. The extension of the proposed Active Flux methods to multidimensional nonlocal problems \cite{aggarwal2015, manoj2026zamp} will be studied in future work. Recently, a total variation diminishing (TVD) fully discrete Active Flux method has been developed for scalar conservation laws in \cite{Barsukow2026_tvd}. A TVD version of the semi-discrete methods considered in this work and a theoretical convergence analysis will be investigated as part of future work.

\section*{Acknowledgements}
Christian Klingenberg and Nikhil Manoj acknowledge funding by the German Science Foundation (DFG) KL 566/24-1 as part of a joint project with the Spanish Agencia Estatal de Investigación (AEI). In addition Christian Klingenberg acknowledges funding by the Deutsche Forschungsgemeinschaft (DFG, German Research Foundation) within SPP 2410 Hyperbolic Balance Laws in Fluid Mechanics: Complexity, Scales, Randomness (CoScaRa), project No. 525941602.

\bibliographystyle{plainurl}
\bibliography{reference}

\end{document}